\documentclass[11pt]{amsart}
\usepackage{amsmath,amssymb,mathtools,mathrsfs}
\usepackage{microtype}
\usepackage{xcolor}
\usepackage[colorlinks=true,linkcolor=blue,citecolor=green!45!black,
 urlcolor=blue]{hyperref}
\usepackage[nameinlink,noabbrev]{cleveref}
\usepackage{enumitem}
\numberwithin{equation}{section}
\newtheorem{theorem}{Theorem}[section]
\newtheorem{proposition}[theorem]{Proposition}
\newtheorem{lemma}[theorem]{Lemma}
\newtheorem{corollary}[theorem]{Corollary}
\theoremstyle{definition}
\newtheorem{definition}[theorem]{Definition}

\newtheorem{remark}[theorem]{Remark}
\newtheorem{conjecture}[theorem]{Conjecture}

\begin{document}

\title[Zhou Valuations and Asymptotic Jumping Numbers]{Zhou Valuations, Asymptotic Jumping Numbers and Quasi-Monomiality}
\author{Shijie Bao}
\address{Department of Mathematics, Graduate School of Science, Osaka Metropolitan University, Osaka 558-8585, Japan}
\email{shijie.bao@omu.ac.jp}

\author{Qi'an Guan}
\address{School of Mathematical Sciences, Peking University, Beijing 100871, China}
\email{guanqian@math.pku.edu.cn}

\author{Zhitong Mi}
\address{School of Mathematics and Statistics, Beijing Jiaotong University, Beijing 100044, China}
\email{zhitongmi@amss.ac.cn}

\author{Xun Sun}
\address{State Key Laboratory of Mathematical Sciences, Academy of Mathematics and Systems Science, Chinese Academy of Sciences, Beijing 100190, China}
\email{sunxun@amss.ac.cn}

\author{Zheng Yuan}
\address{State Key Laboratory of Mathematical Sciences, Academy of Mathematics and Systems Science, Chinese Academy of Sciences, Beijing 100190, China}
\email{yuanzheng@amss.ac.cn}

\author{Xiangyu Zhou}
\address{State Key Laboratory of Mathematical Sciences, Academy of Mathematics and Systems Science, Chinese Academy of Sciences, Beijing 100190, China}
\email{xyzhou@math.ac.cn}
\renewcommand{\shortauthors}{S. Bao, Q. Guan, Z. Mi, X. Sun, Z. Yuan, and X. Zhou}
\date{\today}
\subjclass[2020]{13A18, 14F18, 32U05, 14B05, 32U25}
\keywords{Zhou valuations, quasi-monomial valuations, asymptotic jumping numbers, graded sequence of ideals, multiplier ideals}
\begin{abstract}
We prove that, up to rescaling, Zhou valuations are precisely the real valuations computing an asymptotic jumping number or, equivalently, the quasi-monomial valuations. This proves the algebraic  Jonsson-Musta\c{t}\u{a} conjecture.
\end{abstract}
\maketitle

\section{Introduction}

\subsection{The Jonsson-Musta\c{t}\u{a} and strong openness conjectures}\label{sec:jm}
The log canonical threshold of a nonzero proper ideal is computed
by a prime divisor on a log resolution of the ideal.
It is more challenging to determine which valuations compute
the log canonical threshold of a graded sequence of ideals
(see \cite{X-Z}). For related results, see \cite{JMfin,JM12,Blu18,Xu,Blu21}.

Jonsson-Musta\c{t}\u{a} \cite[Conjecture~7.4]{JM12} asked whether every valuation computing an asymptotic jumping number is quasi-monomial (see also \cite{BGY,BGZ}). They pointed out that a positive answer to this conjecture could be interpreted as a finiteness property of graded sequences, even those that are not finitely generated. They \cite[Theorem~D$'$]{JM14} further showed that  their conjecture implies Demailly's strong openness conjecture for multiplier ideal sheaves \cite{Dem01,Dem}.

Let $X$ be a separated, regular, connected, excellent Noetherian scheme over $\mathbb{Q}$. A real valuation of the function field $K(X)$ is a non-constant map $v:K(X)\to\mathbb{R}\cup\{+\infty\}$ satisfying
\[
v^{-1}(+\infty)=\{0\},\qquad v(fg)=v(f)+v(g),\qquad
v(f+g)\ge\min\{v(f),v(g)\}.
\]
A center $\xi=c_X(v)$ means that $v$ is nonnegative on $\mathcal{O}_{X,\xi}$ and positive on its maximal ideal. Let $\operatorname{Val}_X^*$ consist of the nontrivial real valuations centered on $X$.  By ``an ideal on $X$" we mean ``a coherent ideal sheaf"
$\mathfrak{a}\subseteq\mathcal{O}_X$.
Let $v\in\operatorname{Val}_X^*$ and $\xi=c_X(v)$.
If $\mathfrak{a}_\xi=(f_1,\ldots,f_r)$, we set
\[
v(\mathfrak{a}):=\min_{1\leq i\leq r}v(f_i).
\]

\begin{definition}\label{def:lct}
	Let $\mathfrak{q}$ and $\mathfrak{a}$ be nonzero
	ideals on $X$. The jumping number  is defined as
	\[
	\operatorname{lct}_X^{\mathfrak{q}}(\mathfrak{a}):=\inf\{c\ge0:\mathfrak{q}\not\subseteq\mathcal{J}_X(\mathfrak{a}^c)\},
	\]
	where $\mathcal{J}_X(\mathfrak{a}^c)$ is the multiplier ideal. We call a sequence $\mathfrak{a}_\bullet=(\mathfrak{a}_m)_{m\ge1}$  a graded sequence of ideals if $\mathfrak{a}_i\mathfrak{a}_j\subseteq\mathfrak{a}_{i+j}$. Denote that
	\[
	v(\mathfrak{a}_\bullet):=\inf_{m\ge1}\frac{v(\mathfrak{a}_m)}m,\qquad
	\operatorname{lct}_X^{\mathfrak{q}}(\mathfrak{a}_\bullet):=\sup_{m:\,\mathfrak{a}_m\ne0}m\,\operatorname{lct}_X^{\mathfrak{q}}(\mathfrak{a}_m).
	\]
	When $\mathfrak{q}=\mathcal{O}_X$, we denote $\operatorname{lct}_X^{\mathfrak{q}}(\mathfrak{a}_\bullet)$ by $\operatorname{lct}_X(\mathfrak{a}_\bullet)$.
\end{definition}

$A_X(v)$ is the log discrepancy (see \S\ref{sec:preliminaries}).  By \cite[Corollary~6.9]{JM12},
\begin{equation}\label{eq:lct}
	\operatorname{lct}_X^{\mathfrak{q}}(\mathfrak{a}_\bullet)=
	\inf_{\substack{v\in\operatorname{Val}_X^*\\v(\mathfrak{a}_\bullet)>0}}
	\frac{A_X(v)+v(\mathfrak{q})}{v(\mathfrak{a}_\bullet)} .
\end{equation}
We say  a valuation $v$ computes $\operatorname{lct}_X^{\mathfrak{q}}(\mathfrak{a}_\bullet)$ if it attains the infimum in \eqref{eq:lct}. If  $v$ computes $\operatorname{lct}_X^{\mathfrak{q}}(\mathfrak{a}_\bullet)$,  every positive multiple of $v$ also computes $\operatorname{lct}_X^{\mathfrak{q}}(\mathfrak{a}_\bullet)$.

Let $\lambda=\operatorname{lct}_X^{\mathfrak{q}}(\mathfrak{a}_\bullet)$, and $\mathcal{J}_X(\mathfrak{a}_\bullet^\lambda)$ be the largest of the ideals $\mathcal{J}_X(\mathfrak{a}_m^{\lambda/m})$ with $\mathfrak{a}_m\ne0$. For every generic point $\xi$ of an irreducible component of $V((\mathcal{J}_X(\mathfrak{a}_\bullet^\lambda):\mathfrak{q}))$, there is a valuation centered at $\xi$ computing $\lambda$ \cite[Theorem~7.3]{JM12}.

Let us recall the algebraic Jonsson-Musta\c{t}\u{a} conjecture \cite[Conjecture~7.4]{JM12}
(see \cite[Conjecture~B]{JM12} for the case $\mathfrak{q}=\mathcal{O}_X$ and \cite[Conjecture~C]{JM12} for a
special case on affine space).
\begin{conjecture}\label{conj:jm}
	Let $\mathfrak{a}_\bullet$ be a graded sequence of ideals on $X$ and $\mathfrak{q}$ a nonzero
	ideal on $X$. Assume that $0<\operatorname{lct}_X^{\mathfrak{q}}(\mathfrak{a}_\bullet)<+\infty$.
	\begin{itemize}
		\itshape
		\item \textbf{Weak version.}
		For every $\xi$ as above, there exists a quasi-monomial valuation
		centered at $\xi$ computing $\operatorname{lct}_X^{\mathfrak{q}}(\mathfrak{a}_\bullet)$.
		\item \textbf{Strong version.}
		Every valuation computing $\operatorname{lct}_X^{\mathfrak{q}}(\mathfrak{a}_\bullet)$ is quasi-monomial.
	\end{itemize}
\end{conjecture}

We now consider the analytic setting. Let $X=\operatorname{Spec}\mathcal{O}_o$, where
$\mathcal{O}_o=\mathbb{C}\{z_1,\ldots,z_n\}$ is the local ring of holomorphic germs at
the origin $o\in\mathbb{C}^n$. Denote by $\operatorname{PSH}_o$ the set of plurisubharmonic
germs at $o$ not identically $-\infty$. We write $h\in L^1_o$ if $h$
is integrable with respect to Lebesgue measure near $o$.
For a nonzero ideal $\mathfrak{q}\subseteq\mathcal{O}_o$ with nonzero generators
$g_1,\ldots,g_s$, put $|\mathfrak{q}|^2=\sum_{i=1}^s|g_i|^2$.
For $\varphi\in\operatorname{PSH}_o$, the multiplier ideal and the jumping number
are defined by
\[
\mathcal{J}(\varphi)_o=\{f\in\mathcal{O}_o: |f|^2e^{-2\varphi}\in L^1_o\},\qquad
c_o^{\mathfrak{q}}(\varphi)=\sup\{c\ge0:|\mathfrak{q}|^2e^{-2c\varphi}\in L^1_o\}.
\]
Denote that $c_o(\varphi):=c_o^{\mathcal{O}_o}(\varphi)$.
We have
$c_o^{\mathfrak{q}}(\log|\mathfrak{a}|)=\operatorname{lct}_X^{\mathfrak{q}}(\mathfrak{a})$ (see \cite[\S3.1]{JM14}).

Let us recall the openness conjecture of Demailly-Koll\'ar in
\cite[Remark~5.3]{DK} and the strong openness conjecture of Demailly in
\cite{Dem01,Dem}.
\begin{itemize}
	\itshape
	\item \textbf{Openness conjecture.}
	If $\mathcal{J}(\varphi)_o=\mathcal{O}_o$, then $\mathcal{J}_+(\varphi)_o=\mathcal{O}_o$, where $\mathcal{J}_+(\varphi)_o:=\bigcup_{p>1}\mathcal{J}(p\varphi)_o$.
	\item \textbf{Strong openness conjecture.}
	$\mathcal{J}(\varphi)_o=\mathcal{J}_+(\varphi)_o$ for any $\varphi\in\operatorname{PSH}_o$.
\end{itemize}

The following two conjectures on the volumes of sublevel sets can
imply the openness conjecture and the strong openness conjecture,
respectively.

\smallskip
\noindent\textbf{Demailly-Koll\'ar conjecture}
(see \cite[Remark~4.4]{DK}).
\textit{Let $U$ be an open neighborhood of $o$. If $0<c_o(\varphi)<+\infty$, then}
\begin{equation}\label{eq:dk-estimate}
\liminf_{r\downarrow0}r^{-2c_o(\varphi)}
\operatorname{vol}\{z\in U:\varphi(z)<\log r\}>0.
\end{equation}

\noindent\textbf{Analytic Jonsson-Musta\c{t}\u{a} conjecture}
(see \cite[Conjecture~B$'$]{JM14}).
\textit{If $0<c_o^{\mathfrak{q}}(\varphi)<+\infty$, then}
\begin{equation}\label{eq:jm-estimate}
	\liminf_{r\downarrow0}r^{-2}
	\operatorname{vol}\{z\in U:c_o^{\mathfrak{q}}(\varphi)\varphi(z)
	-\log|\mathfrak{q}(z)|<\log r\}>0.
\end{equation}
For $\mathfrak{q}=(1)$, 
inequality \eqref{eq:jm-estimate} implies \eqref{eq:dk-estimate} by replacing $r$ by $r^{c_o(\varphi)}$.

Jonsson-Musta\c{t}\u{a} \cite[Theorems~D and~D$'$]{JM14} proved
that the weak version of Conjecture~\ref{conj:jm} in dimensions at
most $n$ implies \eqref{eq:jm-estimate} in dimension $n$ (for \eqref{eq:dk-estimate}, use the case $\mathfrak{q}=\mathcal{O}_X$). Inequality \eqref{eq:jm-estimate} shows that $|\mathfrak{q}|^2e^{-2c_o^{\mathfrak{q}}(\varphi)\varphi}$ is not integrable near $o$, hence the strong openness property holds. It means that the weak version of the algebraic Jonsson-Musta\c{t}\u{a} conjecture can imply the strong openness conjecture. Similarly, the case  $\mathfrak{q}=\mathcal{O}_X$ of the weak version of the algebraic Jonsson-Musta\c{t}\u{a} conjecture can imply the openness conjecture.

\

\noindent\textbf{Dimension two.}
Using the valuative tree, Favre-Jonsson \cite[Corollary~5.1]{FJ} proved the Demailly-Koll\'ar conjecture and hence the openness conjecture. Jonsson-Musta\c{t}\u{a} \cite[Theorem~D$'$]{JM14} proved the analytic Jonsson-Musta\c{t}\u{a} conjecture and hence the strong openness conjecture. Both the weak and the strong versions of Conjecture~\ref{conj:jm} have also been proved (see \cite{FJ}, \cite{M09} and \cite[Theorem~7.6 and \S9]{JM12}).

\smallskip
\noindent\textbf{Arbitrary dimension.}
Berndtsson \cite[Theorem~1.1]{Ber13} proved the openness conjecture using complex Brunn-Minkowski inequalities (see also \cite[Theorem~4.4]{Ber}). Guan-Zhou \cite[Theorem~1.1]{GZ} proved the strong openness conjecture by using the Ohsawa-Takegoshi $L^2$ extension theorem \cite{OT}. See also \cite{XiaoZhou26,Zhou20,ZhouSDG,Zhou24}. For the stability of multiplier ideal sheaves, see \cite{GLZ}.

Guan-Zhou also proved the Demailly-Koll\'ar conjecture and the analytic Jonsson-Musta\c{t}\u{a} conjecture (see \cite{GZvol}). Using the concavity theory of minimal $L^2$ integrals,  Guan \cite[Corollary~1.2]{Gsharp} and Bao-Guan-Yuan \cite[Corollary~1.8]{BGYvol}
obtained sharp lower bounds in \eqref{eq:dk-estimate} and in \eqref{eq:jm-estimate}, respectively.

Xu \cite[Theorem~1.1]{Xu} proved the weak version of the algebraic Jonsson-Musta\c{t}\u{a} conjecture for $\mathfrak{q}=\mathcal{O}_X$ as formulated in \cite[Conjecture~B]{JM12}, which completes the algebraic approach to the Demailly-Koll\'ar conjecture and hence to the openness conjecture.

In this paper, we present a proof of the algebraic Jonsson-Musta\c{t}\u{a} conjecture. The strategy of the proof is based on our long-term investigations (see \cite{GZ,GZvol,BGMY,BGY,BGZ}, etc.).

\subsection{Zhou weights and Zhou valuations}\label{sec:zhou}
Let $X=\operatorname{Spec}\mathcal{O}_o$. Based on Guan-Zhou's strong openness property (\cite{GZ,GZvol}), Bao-Guan-Mi-Yuan introduce the following Zhou weights (\cite[Definition~1.2]{BGMY}).

\begin{definition}\label{def:weight}
	Let $\mathfrak{q}$ be a nonzero ideal of $\mathcal{O}_o$. A germ $\Phi\in\operatorname{PSH}_o$ is a Zhou weight related to $|\mathfrak{q}|^2$ if the following conditions hold.
	\begin{enumerate}
		\item[\normalfont (1)] $|\mathfrak{q}|^2e^{-2\Phi}\notin L^1_o$;
		
		 \item[\normalfont (2)]  $|z|^{2N}|\mathfrak{q}|^2e^{-2\Phi}\in L^1_o$ for some positive integer $N$;
		\item[\normalfont (3)] If $\Psi\in\operatorname{PSH}_o$, $\Psi\ge\Phi+O(1)$ and $|\mathfrak{q}|^2e^{-2\Psi}\notin L^1_o$, then $\Psi=\Phi+O(1)$.
	\end{enumerate}
\end{definition}

By the strong openness property,  if $\varphi$ satisfies \textup{(1-2)}, there is a Zhou weight $\Phi\ge\varphi+O(1)$ with $\Phi\ge N\log|z|+O(1)$ for some $N$ (see \cite[Remark~1.3]{BGMY}). By definition, we have $c_o^{\mathfrak{q}}(\Phi)=1$. Let us consider the relative type (see \cite{Ras}) with respect to $\Phi$ (called Zhou number): 
\[
\sigma(u,\Phi)=\sup\{a\ge0:u\le a\Phi+O(1)\},
\]
where $u\in\operatorname{PSH}_o.$
Boucksom-Favre-Jonsson \cite{BFJ} studied the relations among relative types, multiplier ideals and quasi-monomial valuations.

The Zhou number is a generalization of the notions of the Lelong number (see \cite{Lelong57}) and the Kiselman number (see \cite{Kiselman00}).
By using the volume estimate result in \cite{GZvol}, Bao-Guan-Mi-Yuan \cite[Theorem 1.6]{BGMY} proved an  integral representation of the Zhou number: 
\begin{theorem}
	Let $\Phi$ be a Zhou weight related to $|\mathfrak{q}|^{2}$.
Then for  $\psi\in\operatorname{PSH}_o$,
\begin{equation}\nonumber
	\begin{split}
		\sigma(\psi,\Phi)
		&=
		\lim_{t\to+\infty}
		\frac{\int_{\{\Phi<-t\}}|\mathfrak{q}|^{2}(-\psi)}
		{t\int_{\{\Phi<-t\}}|\mathfrak{q}|^{2}}.
	\end{split}
\end{equation}
\end{theorem}
Then we know that 
\[
v_\Phi(f)=\sigma(\log|f|,\Phi)\quad(0\ne f\in\mathcal{O}_o),\qquad v_\Phi(0)=+\infty
\]
gives a real valuation on $\operatorname{Frac}\mathcal{O}_o$ centered at $o$, called a Zhou valuation. All monomial valuations centered at $o$ are Zhou valuations related to $1$ (\cite[Example 1.5]{BGMY}). The valuation is quasi-monomial if $\Phi\ge\psi+O(1)$ for some $\psi$ with analytic singularities and $c_o^{\mathfrak{q}}(\psi)=1$ (\cite[Proposition~1.13]{BGMY-exi}).

Bao-Guan-Yuan \cite{BGY} characterized the valuations on $\mathcal{O}_o$ that appear as Zhou
valuations (an answer to a question asked by Jonsson), and introduced $\mathcal A(v)$ to relate Zhou valuations to the algebraic Jonsson-Musta\c{t}\u{a} Conjecture. 

\textit{Let $v$ be centered at $o$. There is a  Zhou weight $\Phi$ related to $|\mathfrak{q}|^2$ such that $v=v_\Phi$ if and only if $v$ is maximal for pointwise comparison on $\mathcal{O}_o$ among valuations $u$ centered at $o$ satisfying
	\begin{equation}
	\label{eq:lct-bound}
	\mathfrak{q}\not\subseteq\mathcal{J}\!\left(\tfrac1m\log|\mathfrak{a}^u_m|\right)_o
	\qquad (m\ge1),
\end{equation}
where $\mathfrak{a}^u_m:=\{f\in\mathcal{O}_o:u(f)\ge m\}$.}

By the definition of $\operatorname{lct}$ and the strong openness property,  condition \eqref{eq:lct-bound} means $m\,\operatorname{lct}_X^{\mathfrak{q}}(\mathfrak{a}^u_m)\le1$ for every $m$, which is equivalent to $\operatorname{lct}_X^{\mathfrak{q}}(\mathfrak{a}^u_\bullet)\le1$.

Based on this characterization, Bao-Guan-Zhou \cite{BGZ} introduced the algebraic Zhou valuation for the general scheme $X$. We say $w\ge v$ if $w(\mathfrak{b})\ge v(\mathfrak{b})$ for any nonzero ideal $\mathfrak{b}$ on $X$. 

\begin{definition}\label{def:alg}
	A Zhou valuation related to $\mathfrak{q}$ is a maximal element among the valuations $v$ satisfying $\operatorname{lct}_X^{\mathfrak{q}}(\mathfrak{a}^v_\bullet)\le1$. We denote the set of all Zhou valuations by $\operatorname{ZVal}_X(\mathfrak{q})$, or $\operatorname{ZVal}_R(\mathfrak{q})$ if $X=\operatorname{Spec} R$.
\end{definition}

Bao-Guan-Zhou \cite{BGZ} proved the following properties. Some related results in the case $X=\operatorname{Spec}\mathcal{O}_o$ can be seen in \cite{BGY}.
\begin{theorem}\label{thm:bgz}
	Let $0\ne\mathfrak{q}\subseteq\mathcal{O}_X$.
	\begin{enumerate}
		\item[\normalfont (1)] If $v\in\operatorname{ZVal}_X(\mathfrak{q})$, then
		\[
		\operatorname{lct}_X^{\mathfrak{q}}(\mathfrak{a}^v_\bullet)=A_X(v)+v(\mathfrak{q})=1.
		\]
		The valuations computing $\operatorname{lct}_X^{\mathfrak{q}}(\mathfrak{a}^v_\bullet)$ are precisely the positive multiples of $v$.
		\item[\normalfont (2)] If $0<\operatorname{lct}_X^{\mathfrak{q}}(\mathfrak{a}_\bullet)<+\infty$, there exists a  Zhou valuation related to $\mathfrak{q}$, which  computes $\operatorname{lct}_X^{\mathfrak{q}}(\mathfrak{a}_\bullet)$.
		\item[\normalfont (3)] The following assertions are equivalent.
		\begin{enumerate}[label=\textup{(\alph*)},leftmargin=2.3em]
			\item For any nonzero $\mathfrak{q}$ and $\mathfrak{a}_\bullet$ such that $\operatorname{lct}_X^{\mathfrak{q}}(\mathfrak{a}_\bullet)\in(0,+\infty)$, there is a quasi-monomial valuation computing $\operatorname{lct}_X^{\mathfrak{q}}(\mathfrak{a}_\bullet)$.
			\item All Zhou valuations are quasi-monomial.
		\end{enumerate}
	\end{enumerate}
\end{theorem}

Part \textup{(3)(a)} is the weak version of the algebraic Jonsson-Musta\c{t}\u{a} conjecture without a prescribed center. Based on Favre-Jonsson's, Jonsson-Musta\c{t}\u{a}'s and Xu's results, Bao-Guan-Zhou \cite{BGZ} proved that Zhou valuations are quasi-monomial when $\mathfrak{q}=\mathcal{O}_X$ or $\dim X\le2$. Conversely, Jonsson asked whether every nontrivial quasi-monomial valuation becomes a Zhou valuation for some ideal after rescaling (see \cite[Question A.1]{BGZ}). 

\subsection{Main results}\label{sec:core}
\pdfbookmark[3]{The main theorem and the JM conjecture}{main-result}

In this section, we present our main result, that every real valuation computing an asymptotic jumping number is a positive multiple of a Zhou valuation, or equivalently,  a quasi-monomial valuation.

\begin{theorem}\label{thm:main}
	Let $X$ be as in \S\ref{sec:jm} and $v\in\operatorname{Val}_X^*$. The following conditions are equivalent.
	\begin{enumerate}
		\item[\normalfont (1)] There are a nonzero ideal $\mathfrak{q}$ and a graded sequence $\mathfrak{a}_\bullet$ such that $v$ computes $\operatorname{lct}_X^{\mathfrak{q}}(\mathfrak{a}_\bullet)\in(0,+\infty)$.
		\item[\normalfont (2)] $cv$ is a Zhou valuation related to some nonzero ideal $\mathfrak{b}$ for some constant $c>0$.
		\item[\normalfont (3)]  $v$ is a quasi-monomial valuation.
	\end{enumerate}
	In \textup{(2)} one has $c=(A_X(v)+v(\mathfrak{b}))^{-1}$. 
	If $X$ is affine, $\mathfrak{b}$ can be chosen to be a principal ideal.
\end{theorem}

Theorem~\ref{thm:main} confirms the algebraic Jonsson-Musta\c{t}\u{a}
conjecture. Indeed, 
\textup{(1)}$\Rightarrow$\textup{(3)} implies the strong
version, and the weak version follows from the strong version
and the existence of computing valuations in \cite{JM12}.

\begin{corollary}\label{c:jm}
	Both the strong and the weak versions of the algebraic Jonsson-Musta\c{t}\u{a} Conjecture (i.e., Conjecture~\ref{conj:jm}) hold.
\end{corollary}

\smallskip

We briefly outline the proof of the main theorem (Theorem~\ref{thm:main}).
For $(3)\Rightarrow(2)$, we use the monomial structure of $v$
on a suitable birational model and the maximality criterion
for Zhou valuations (Lemma~\ref{l:zhou-max}).
And  $(2)\Rightarrow(1)$ follows from
Theorem~\ref{thm:bgz}.

For $(1)\Rightarrow(3)$, the reduction of Jonsson-Musta\c{t}\u{a} (Theorem~\ref{thm:reduce}) and Proposition~\ref{p:qm} show that it suffices to assume $v$ is a Zhou valuation on
$k[z_1,\ldots,z_n]$, with center at $o$ and residue field $k$. An important ingredient is a division property of Zhou valuations (Proposition~\ref{p:division}).
After passing to a Zhou valuation on $\mathcal{O}_o$ by Lemma~\ref{l:base}, we use a characterization of Zhou valuations (Proposition~\ref{p:test}), Guan-Zhou's strong openness property and Skoda's $L^2$ division theorem to prove Proposition~\ref{p:division}.

Finally, combining the division property with a counting argument for the value semigroup, we prove that $v$ is an Abhyankar valuation and hence quasi-monomial.

\section{Preliminaries}\label{sec:preliminaries}
In this section, we give some preliminaries.

\subsection{Quasi-monomial valuations and Log discrepancies}

\

Recall that $X$ is a separated, regular, connected, excellent Noetherian scheme over $\mathbb{Q}$.
A quasi-monomial valuation in $\operatorname{Val}_X$ is a
valuation that is monomial in some local coordinates on some birational
model of $X$. 
For the convenience of the reader, we recall the definition of quasi-monomial valuations briefly. We refer to {\cite{JM12}} for the detailed discussion of quasi-monomial valuations.

A log-smooth pair $(Y,D)$ over $X$ consists of a proper birational morphism $\pi:Y\to X$ with $Y$ regular and a reduced simple normal crossings divisor $D$ containing the exceptional locus. By {\cite{JM12}}, we can always consider a quasi-monomial valuation as belonging to some log-smooth pair $(Y,D)$.

Let $\eta$ be the generic point of an irreducible component $Z$ of $D_1\cap D_2\cap \cdots \cap D_s$, where $\{D_i\}_{i=1}^s$ are components of $D$. The local defining equations $y_i$ of $D_i$ at $\eta$ form a regular system of parameters of $\mathcal{O}_{Y,\eta}$.

Recall that $k(\eta)=\mathcal{O}_{Y,\eta}/\mathfrak{m}_\eta$ and the completed ring of $\mathcal{O}_{Y,\eta}$ is $\widehat{\mathcal{O}}_{Y,\eta}\simeq k(\eta)[[y_1,\ldots,y_s]]$, i.e., the formal power series ring with coefficients in $k(\eta)$.

\begin{definition}\label{def:qm}
	Let $f\in\widehat{\mathcal{O}}_{Y,\eta}\simeq k(\eta)[[y_1,\ldots,y_s]]$. For $\alpha\in\mathbb{R}_{>0}^s$ set
	\begin{equation}\label{eq:mon}
		v_\alpha(f)=\min_{c_\mu\ne0}\langle\mu,\alpha\rangle,\qquad
		\text{where} \quad f=\sum_{\mu\in\mathbb{Z}_{\ge0}^s}c_\mu y^\mu\ne0.
	\end{equation}
	Restrict formula \eqref{eq:mon} to $\mathcal{O}_{Y,\eta}$ and extend $v_\alpha(\cdot)$ by quotients to $K(X)=K(Y)=\operatorname{Frac}(\mathcal{O}_{Y,\eta})$ and we get a valuation $v_\alpha(\cdot)$ on $K(X)$. The valuation $v_\alpha(\cdot)$ constructed as above is called a quasi-monomial valuation. 
\end{definition}
We also denote by $\text{QM}_{\eta}(Y,D)$ the set of all quasi-monomial valuations $v$ that can be described at the point $\eta\in Y$ as above. We put $\text{QM}(Y,D)=\cup_{\eta}\text{QM}_{\eta}(Y,D)$.

Let $E$ be a divisor over $X$, i.e., there exists a proper birational morphism $\pi:Y\to X$ with $Y$ regular and $E$ a prime divisor on $Y$.
One can define the divisorial valuation $\operatorname{ord}_E$ by 
$$\operatorname{ord}_E(f):=\operatorname{ord}_E(\pi^*f),$$
for $f\in K(X)$. By definition, divisorial valuations are quasi-monomial valuations.
The log discrepancy of a divisorial valuation $\operatorname{ord}_E$ is defined as 
$$A_X(\operatorname{ord}_E):=1+\operatorname{ord}_E(K_{Y/X}),$$
where $K_{Y/X}:=K_Y-\pi^*K_X$ is the relative canonical divisor of $\pi:Y\to X$. Assume that $v\in \text{QM}(Y,D)$. The log discrepancy of $v$ is defined as
$$A_X(v):=\sum_{i=1}^s v(D_i) A_X(\operatorname{ord}_{D_i})=\sum_{i=1}^s v(D_i) \big(1+\operatorname{ord}_{D_i}(K_{Y/X})\big).$$

Now we recall the definition of the log discrepancy
of an arbitrary valuation following
\cite{JM12}.
Let $w\in\operatorname{Val}_X^*$ and let $(Y,D)$ be a log-smooth pair
over $X$. Let $D_1,\ldots,D_s$ be all the irreducible
components of $D$ containing $c_Y(w)$.
Let $\eta$ be the generic point of the irreducible
component of $D_1\cap\cdots\cap D_s$ containing $c_Y(w)$.
The retraction $r_{Y,D}(w)$ of $w$ is defined to be
the quasi-monomial valuation at $\eta$ with weights
\[
\alpha=(w(D_1),\ldots,w(D_s))
\]
with respect to the local defining equations
of $D_1,\ldots,D_s$ at $\eta$.
If $c_Y(w)\notin \operatorname{Supp}(D)$,
we set $r_{Y,D}(w)$ to be the trivial valuation.
The log discrepancy of $w$ is defined by
\[
A_X(w):=\sup_{(Y,D)} A_X(r_{Y,D}(w))
\in(0,+\infty],
\]
where the supremum is taken over all log-smooth
pairs $(Y,D)$ over $X$.

The following lemma discusses the relation between $A_X(w)$ and $A_X(r_{Y,D}(w))$.

\begin{lemma}[{\cite[Section 5]{JM12}}]
	\label{l:ret}
	For every log-smooth pair $(Y,D)$ and $w\in\operatorname{Val}_X^*$,
	\[
	A_X(w)=A_Y(w)+w(K_{Y/X})\ge A_X(r_{Y,D}(w))=w(K_{Y/X}+D).
	\]
	Equality holds if and only if $w=r_{Y,D}(w)$. 
\end{lemma}

Now we recall the characterization of a quasi-monomial valuation in terms of its numerical invariants.
Let $v\in \operatorname{Val}^*_X$ be a valuation (may not be quasi-monomial) and denote $\xi=c_X(v)$. 
Let $k_v$ and $k(\xi)$ be the residue fields of the valuation ring $\mathcal{O}_v$ and of $\mathcal{O}_{X,\xi}$, i.e., $k_v=\mathcal{O}_v/\mathfrak{m}_v$ and $k(\xi)=\mathcal{O}_{X,\xi}/\mathfrak{m}_\xi$. We denote the transcendence degree of $v$ by 
$$\operatorname{trdeg}_X(v):=\operatorname{trdeg}\big(k_v/k(\xi)\big).$$
Let $\Gamma_v=v(K(X)^\times)\subseteq\mathbb{R}$ be the value group of $v$. We denote the rational rank of $v$ by
$$
\operatorname{rat.rk}(v):=\dim_{\mathbb{Q}} \big(\Gamma_v\otimes_{\mathbb{Z}} \mathbb{Q}\big).
$$

The following lemma is vital to determine if a valuation is quasi-monomial.
\begin{lemma}[Abhyankar inequality, see {\cite{Abh56}}]
	\label{l:abhy}
	For every $v\in\operatorname{Val}^{*}_X$, one has
	\begin{equation}\nonumber
		\label{eq:abhy}
		\operatorname{rat.rk}(v)+\operatorname{trdeg}_X(v)\le\dim \mathcal{O}_{X,\xi}.
	\end{equation}
	Equality holds if and only if $v$ is quasi-monomial (see \cite[Proposition~2.8]{ELS03} and \cite[Proposition~3.7]{JM12}).
\end{lemma}

In \cite{JM12}, Jonsson-Musta\c{t}\u{a} reduced the conjecture \ref{conj:jm} to the following conjecture.
\begin{conjecture}[{\cite[Conjecture~7.5]{JM12}}]\label{conj:jm-affine}
	Let $X=\mathbb A_k^n$, where $k$ is an algebraically closed field
	of characteristic zero and $n\ge 1$. Let $\mathfrak{a}_\bullet$ be a graded sequence
	of ideals on $X$ and $\mathfrak{q}$ a nonzero ideal on $X$ such that
	\[
	0<\operatorname{lct}_X^{\mathfrak{q}}(\mathfrak{a}_\bullet)<+\infty
	\qquad\text{and}\qquad
	\mathfrak{a}_1\supseteq\mathfrak{m}^p,
	\]
	where $p\ge 1$ and $\mathfrak{m}=\mathfrak{m}_\xi$ is the ideal defining a closed
	point $\xi\in X$.
	\begin{itemize}
		\itshape
		\item \textbf{Weak version.}
		There exists a quasi-monomial valuation $v\in\operatorname{Val}_X^*$ such that
		$c_X(v)=\xi$ and $v$ computes $\operatorname{lct}_X^{\mathfrak{q}}(\mathfrak{a}_\bullet)$.
		
		\item \textbf{Strong version.}
		Any valuation $v\in\operatorname{Val}_X^*$ with $\operatorname{trdeg}_X(v)=0$ that computes
		$\operatorname{lct}_X^{\mathfrak{q}}(\mathfrak{a}_\bullet)$ must be quasi-monomial.
	\end{itemize}
\end{conjecture}
Jonsson-Musta\c{t}\u{a} \cite{JM12} established the following relation between the conjecture \ref{conj:jm} and the conjecture \ref{conj:jm-affine}.
\begin{theorem}[{\cite[Theorem~7.6]{JM12}}]\label{thm:reduce}
	Let $N$ be a fixed positive integer. If the weak (resp. strong) version of Conjecture~\ref{conj:jm-affine} holds for every $n\le N$, then the weak (resp. strong) version of Conjecture~\ref{conj:jm} holds for every $X$ with $\dim X\le N$.
\end{theorem}
It follows from Theorem~\ref{thm:reduce} that to prove
the weak or the strong version of Conjecture~\ref{conj:jm} for $\dim X\le N$, it suffices to prove the conjecture \ref{conj:jm-affine} for $\dim X\le N$.

In the following, we only consider the conjecture \ref{conj:jm-affine}. Let $X, k, \mathfrak{a}_\bullet, \mathfrak{q}, v$ be as in the conjecture \ref{conj:jm-affine}.
Since $0<v(\mathfrak{a}_\bullet)\le v(\mathfrak{a}_1)\le p\,v(\mathfrak{m})$, every valuation $v$ computing $\operatorname{lct}_X^{\mathfrak{q}}(\mathfrak{a}_\bullet)$ is centered at $\xi$. Although Conjecture~\ref{conj:jm} allows schemes of infinite Krull dimension. The following remark tells that it suffices to prove Conjecture \ref{conj:jm-affine} for every $n\ge 1$.

\begin{remark}\label{r:local}
	We note that the dimension bound $N$ in
	Theorem~\ref{thm:reduce} is fixed.
	In general, a regular excellent Noetherian scheme $X$
	over $\mathbb{Q}$ need not be finite-dimensional.
	Indeed, although
	\[
	\dim\mathcal{O}_{X,\xi}<+\infty
	\quad\text{for every }\xi\in X,
	\]
	the Krull dimension of $X$, defined by
	\[
	\dim X=\sup_{\xi\in X}\dim\mathcal{O}_{X,\xi},
	\]
	may be infinite.
	
	Nevertheless, the strong version of
	Conjecture~\ref{conj:jm} in every finite dimension
	implies the general case.
	Indeed, suppose that $v\in\operatorname{Val}_X^*$ computes
	\[
	\lambda=\operatorname{lct}_X^{\mathfrak{q}}(\mathfrak{a}_\bullet)
	=\frac{A_X(v)+v(\mathfrak{q})}{v(\mathfrak{a}_\bullet)}
	\in(0,+\infty).
	\]
	Let $\xi=c_X(v)$ and put
	\[
	B=\widehat{\mathcal{O}}_{X,\xi},
	\qquad X'=\operatorname{Spec} B.
	\]
	Since $\mathcal{O}_{X,\xi}$ is a Noetherian local ring,
	we have
	\[
	\dim X'=\dim B=\dim\mathcal{O}_{X,\xi}<+\infty.
	\]
	Since $A_X(v)<+\infty$, it follows from
	\cite[Corollary~5.11]{JM12} that $v$ admits
	a unique extension $\widehat v$ centered at
	the closed point of $X'$.
	Moreover, by \cite[Remark~7.2 and
	Proposition~7.12]{JM12}, we have
	\[
	\lambda
	=\operatorname{lct}_{X'}^{\mathfrak{q} B}(\mathfrak{a}_\bullet B)
	=\frac{A_{X'}(\widehat v)+\widehat v(\mathfrak{q} B)}
	{\widehat v(\mathfrak{a}_\bullet B)}.
	\]
	Thus $\widehat v$ computes
	$\operatorname{lct}_{X'}^{\mathfrak{q} B}(\mathfrak{a}_\bullet B)$.
	Applying the finite-dimensional case of the strong
	version of Conjecture~\ref{conj:jm}, we conclude that
	$\widehat v$ is quasi-monomial.
	It then follows from \cite[Lemma~3.10]{JM12}
	that $v$ is quasi-monomial.
	
	Consequently, by Theorem~\ref{thm:reduce},
	to prove the strong version of Conjecture~\ref{conj:jm}
	in full generality, it suffices to establish the strong
	version of Conjecture~\ref{conj:jm-affine} for every $n\geq 1$.
\end{remark}

Let $\pi:Y\to X$ be a common log resolution of
nonzero ideals $\mathfrak{a}_1,\ldots,\mathfrak{a}_r$ on $X$ (see \cite[Theorem~1.1.11]{Tem}).
Write
\[
\mathfrak{a}_i\mathcal{O}_Y=\mathcal{O}_Y(-F_i),\qquad i=1,\ldots,r,
\]
where each $F_i$ is an effective integral divisor on $Y$.
Let $D$ be the reduced divisor such that
\[
\operatorname{Supp}(D)
=\operatorname{Exc}(\pi)\cup
\bigcup_{i=1}^r\operatorname{Supp}(F_i).
\]
By the definition of a common log resolution,
$D$ is a simple normal crossings divisor.
In particular, $(Y,D)$ is a log-smooth pair over $X$,
and both $K_{Y/X}$ and the $F_i$ are supported on $D$.

For any $w\in\operatorname{Val}_X^*$, we have
\[
w(\mathfrak{a}_i)=w(F_i),\qquad i=1,\ldots,r.
\]
For $t_i\geq0$, set $L=\sum_{i=1}^r t_iF_i$ and put
\[
\mathcal L_L:=\mathcal{O}_Y(K_{Y/X}-\lfloor L\rfloor).
\]
By the definition of multiplier ideal sheaves, one has $
\mathcal{J}_X\Big(\prod_{i=1}^r\mathfrak{a}_i^{t_i}\Big)
=\pi_*\mathcal L_L.$

We present the following valuative criterion for multiplier ideals, which will be used in the proof of our main theorem. We believe Lemma \ref{l:multiplier} is well known to experts. For the convenience of the readers, we give a proof.
\begin{lemma}[A valuative criterion for multiplier ideals]\label{l:multiplier}
	For an open set $U\subseteq Y$ and a nonzero rational function $s$, we have
	$s\in\mathcal L_L(U)$ if and only if 
	\begin{equation}
		\label{eq:val-condition}
		A_X(w)+w(s)>w(L)  
	\end{equation}
	holds for any $w\in\operatorname{Val}_X^*$ with $ c_Y(w)\in U$.

	As a consequence, for any nonzero ideal $\mathfrak{b}$, one has
	$\mathfrak{b}\subseteq\mathcal{J}_X\Big(\prod_i\mathfrak{a}_i^{t_i}\Big)$ if and only if
	$
	A_X(w)+w(\mathfrak{b})>\sum_i t_i w(\mathfrak{a}_i)$
	holds for any $w\in\operatorname{Val}_X^*
	$.
\end{lemma}
\begin{proof}
	Firstly, we prove the sufficient part.
	
	Assume that $s\in\mathcal L_L(U)$. By definition, this means $\operatorname{div}(s)+K_{Y/X}\ge\lfloor L\rfloor$ on $U$. Let $w\in \operatorname{Val}_X^*$ with
	$c_Y(w)\in U$. 
	
	Assume that $c_Y(w)\in D$.
	It follows from $\operatorname{div}(s)+K_{Y/X}\ge\lfloor L\rfloor$ on $U$ that $w(s)+ w(K_{Y/X})\ge w(\lfloor L\rfloor)$.
	Lemma 
	~\ref{l:ret} gives
	\begin{equation}
		\label{eq:val-criterion1}
		A_X(w)+w(s)\ge w(K_{Y/X}+D)+w(s)\ge w(D+\lfloor L\rfloor).
	\end{equation}
	
	Note that $D$ is a reduced divisor such that \[
	\operatorname{Supp}(D)
	=\operatorname{Exc}(\pi)\cup
	\bigcup_{i=1}^r\operatorname{Supp}(F_i).
	\] Then $D=\sum_i 1\cdot D_i$, where the $D_i$ are the irreducible components of $D$. This implies that every component $D_i$ of $D$ has a positive coefficient in $D+\lfloor L\rfloor-L$. Hence $w(D+\lfloor L\rfloor-L)>0$, i.e., $w(D+\lfloor L\rfloor)>w(L)$. Combining with \eqref{eq:val-criterion1}, we have
	\begin{equation}\nonumber
		\label{eq:val-criterion2}
		A_X(w)+w(s)\ge w(D+\lfloor L\rfloor)>w(L).
	\end{equation}

	Assume that $c_Y(w)\in U\backslash{D}$. Then one has $w(s)\ge0$ and $w(L)=0$. Note that $A_X(w)$ is always positive. We know that 
	$$    A_X(w)+w(s)>w(L)$$
	always holds.
	This proves the sufficient part.
	
	Secondly, we prove the necessity part.
	
	Note that $s\in\mathcal L_L(U)$ if and only if $\operatorname{div}(s)+K_{Y/X}-\lfloor L\rfloor$ is an effective divisor on $U$. Let $E$ be any prime divisor on $Y$ such that $E\cap U \neq \emptyset$.
	
	Let $w=\operatorname{ord}_E$. The inequality \eqref{eq:val-condition} gives $1+\operatorname{ord}_E(K_{Y/X})+\operatorname{ord}_E(s)>\operatorname{ord}_E(L)$. Hence $\operatorname{div}(s)+K_{Y/X}-\lfloor L\rfloor$ has a nonnegative coefficient on each prime divisor $E$ such that $E\cap U \neq \emptyset$. This means $\operatorname{div}(s)+K_{Y/X}-\lfloor L\rfloor$ is an effective divisor on $U$. 
	This proves the necessity part.

	For the last assertion, note that $\mathfrak{b}$ is locally finitely generated and $
	\mathcal{J}_X\Big(\prod_{i=1}^r\mathfrak{a}_i^{t_i}\Big)
	=\pi_*\mathcal L_L.$
	Applying the valuative criterion to local generators $f_1,\ldots,f_p$
	of $\mathfrak{b}$ and observing that
	\[
	w(\mathfrak{b})=\min_{1\leq j\leq p}w(f_j).
	\] We can get the conclusion.
\end{proof}

\subsection{Zhou valuations and Tian functions}\label{sec:tian}

In this section, we discuss the Zhou valuations and Tian functions.

Let $\mathfrak{q}$ be a nonzero ideal on $X$. Let us recall the definition of Tian functions (see \cite{BGMY,BGZ}).
\begin{definition}\label{def:tian}
	For $\mathfrak{b}\ne0$, $v\in\operatorname{Val}_X^*$ and $t\in(-\varepsilon_0,+\infty)$ with small
	enough $\varepsilon_0>0$, the Tian function is defined as
	\begin{equation}\nonumber
		\mathcal T_{\mathfrak{b},v}(t)
		:=\sup_{m\ge1}\ m\inf_{\substack{w\in\operatorname{Val}_X^*\\ w(\mathfrak{a}^v_m)>0}}
		\frac{A_X(w)+w(\mathfrak{q})+t\,w(\mathfrak{b})}{w(\mathfrak{a}^v_m)}.
	\end{equation}
	For $X=\operatorname{Spec}\mathcal{O}_o$, the analytic Tian function of $\psi,u\in\operatorname{PSH}_o$ is defined as
	\begin{equation}\nonumber
		T_{\psi,u}(t):=\sup\{c\ge0:|\mathfrak{q}|^2e^{2t\psi-2cu}\in L^1_o\}.
	\end{equation}
\end{definition}

Let $\Phi$ be a Zhou weight related to $|\mathfrak{q}|^2$, and $0\ne\mathfrak{b}\subseteq\mathcal{O}_o$. Then
	$T_{\log|\mathfrak{b}|,\Phi}(t)=\mathcal T_{\mathfrak{b},v_{\Phi}}(t)$ (see \cite{BGZ}) for $t>-\varepsilon$ ($\varepsilon>0$ is small enough).

Let us recall some properties of Tian functions with respect to Zhou valuations (see \cite{BGMY,BGZ,BGMY-exi}).

\begin{lemma}\label{l:tian} Let $v\in\operatorname{Val}_X^*$ such that $A_X(v)<+\infty$ and $\operatorname{lct}_X^{\mathfrak{q}}(\mathfrak{a}^v_\bullet)\in(0,+\infty).$
	
	\begin{enumerate}
		\item[\normalfont (1)]  $v$ computes $\operatorname{lct}_X^{\mathfrak{q}}(\mathfrak{a}^v_\bullet)$ if and only if $\mathcal T_{\mathfrak{b},v}$ is linear on $[0,+\infty)$ for every $\mathfrak{b}$. In this case
		\[
		\mathcal T_{\mathfrak{b},v}(t)=A_X(v)+v(\mathfrak{q})+t\,v(\mathfrak{b})\qquad(t\ge0).
		\]
		\item[\normalfont (2)]  $v\in\operatorname{ZVal}_X(\mathfrak{q})$ if and only if the linearity in \textup{(1)} holds, $\mathcal T_{\mathfrak{b},v}(0)=1$, and  $\mathcal T_{\mathfrak{b},v}$ is differentiable at $t=0$ for any $\mathfrak{b}$. Then $\mathcal T_{\mathfrak{b},v}'(0)=v(\mathfrak{b})$. Especially, for a Zhou weight $\Phi$ related to $|\mathfrak{q}|^2$ and any $\psi\in\operatorname{PSH}_o$,
		$T_{\psi,\Phi}(t)=1+t\,\sigma(\psi,\Phi)$ for any $t\ge0$.
	\end{enumerate}
\end{lemma}

For a Zhou weight $\Phi$ related to $|\mathfrak{q}|^2$ and  $\psi\in\operatorname{PSH}_o$,  we have 
\begin{equation}\label{eq:mult}
\sigma(\psi,\Phi)<c_o^{(f)}(\Phi)= \operatorname{lct}_X^{(f)}(\mathfrak{a}^{v_{\Phi}}_{\bullet})\le A_X(v_{\Phi})+v_{\Phi}(f),
\end{equation}
where $0\ne f\in\mathcal{J}(\psi)_o$, and the first inequality follows from $\psi\le\sigma(\psi,\Phi)\Phi+O(1)$ and the integrability of $|f|^2e^{-2(1+\delta)\psi}$ for some $\delta>0$ (strong openness property).

 By \cite[Lemma~2.4]{JM12}, for $v,w\in\operatorname{Val}_X^*$, we  have
\begin{equation}\label{eq:ratio}
	w(\mathfrak{a}^v_\bullet)=\inf_{\substack{0\ne\mathfrak{b}\subseteq\mathcal{O}_X\\v(\mathfrak{b})>0}}
	\frac{w(\mathfrak{b})}{v(\mathfrak{b})},\qquad v(\mathfrak{a}^v_\bullet)=1.
\end{equation}

Let us recall the following result about computing lct (\cite[Theorem~7.8]{JM12}).
\begin{proposition}\label{p:comparison}
	Assume $A_X(v)<+\infty$. The following conditions are equivalent.
	\begin{enumerate}
		\item[\normalfont (1)] The valuation $v$ computes $\operatorname{lct}_X^{\mathfrak{q}}(\mathfrak{a}_\bullet)\in(0,+\infty)$ for some graded sequence $\mathfrak{a}_\bullet$.
		\item[\normalfont (2)] $\operatorname{lct}_X^{\mathfrak{q}}(\mathfrak{a}^v_\bullet)=A_X(v)+v(\mathfrak{q})$.
		\item[\normalfont (3)] For every $w\ge v$, one has $A_X(w)+w(\mathfrak{q})\ge A_X(v)+v(\mathfrak{q})$.
	\end{enumerate}
\end{proposition}

The strict form of \textup{(3)} characterizes Zhou valuations.
\begin{lemma}
	\label{l:zhou-max}
	$\frac{v}{A_X(v)+v(\mathfrak{q})}\in\operatorname{ZVal}_X(\mathfrak{q})$ if and only if $A_X(w)+w(\mathfrak{q})>A_X(v)+v(\mathfrak{q})$ holds for any $w\ge v,\ w\ne v$. In particular, if $X=\operatorname{Spec} R$, $\mathfrak{q}$ can be chosen as a principal ideal.
	
\end{lemma}
\begin{proof}
	Without loss of generality, assume $A_X(v)+v(\mathfrak{q})=1$. For the ``$\Rightarrow$" part, if $v\in\operatorname{ZVal}_X(\mathfrak{q})$ and $w\ge v$ satisfies $A_X(w)+w(\mathfrak{q})=1$, then $\operatorname{lct}_X^{\mathfrak{q}}(\mathfrak{a}^w_\bullet)\le1$ by \eqref{eq:ratio}. The definition of a Zhou valuation implies that $w=v$.
	
	For the ``$\Leftarrow$" part, the equivalence of \textup{(2)} and \textup{(3)} in Proposition~\ref{p:comparison} implies $\operatorname{lct}_X^{\mathfrak{q}}(\mathfrak{a}^v_\bullet)=1$. By the existence result for Zhou valuations (see \cite[Corollary~3.4]{BGZ}), there exists $w\in\operatorname{ZVal}_X(\mathfrak{q})$ such that $w\ge v$. Theorem~\ref{thm:bgz} gives $A_X(w)+w(\mathfrak{q})=1$, hence $w=v$ by the assumption.
	
	In particular, if $X=\operatorname{Spec} R$ and $v\in\operatorname{ZVal}_R(\mathfrak{q})$, choose $h\in\mathfrak{q}$ such that $v(h)=v(\mathfrak{q})$. Since $w(h)\ge w(\mathfrak{q})$ for any valuation $w\ge v$, we have $v\in\operatorname{ZVal}_R((h))$.
\end{proof}

\begin{proposition}\label{p:test}
	Suppose that $A_X(v)+v(\mathfrak{q})=1$. Then $v\in\operatorname{ZVal}_X(\mathfrak{q})$ if and only if the following equivalence holds for any nonzero ideals $\mathfrak{a},\mathfrak{b}$.
	\begin{equation}\label{eq:test}
		v(\mathfrak{a})>v(\mathfrak{b})\quad\Longleftrightarrow\quad
		\mathfrak{q}\mathfrak{a}\subseteq\mathcal{J}_X\big((\mathfrak{a}^v_m)^{1/m}(\mathfrak{a}+\mathfrak{b})\big)
		\quad\text{for some $m\ge1$}.
	\end{equation}
	For a Zhou weight $\Phi$ related to $|\mathfrak{q}|^2$, we have
	\begin{equation}\nonumber
		v_{\Phi}(\mathfrak{a})>v_{\Phi}(\mathfrak{b})\quad\Longleftrightarrow\quad
		\frac{|\mathfrak{a}|^2}{|\mathfrak{a}|^2+|\mathfrak{b}|^2}\,|\mathfrak{q}|^2 e^{-2\Phi}\in L^1_o .
	\end{equation}
\end{proposition}
\begin{proof}

	\emph{The analytic criterion. }Suppose that $v_{\Phi}(\mathfrak{a})>v_{\Phi}(\mathfrak{b})$. Choose $\lambda\in(v_{\Phi}(\mathfrak{b}),v_{\Phi}(\mathfrak{a}))$. 
	Note that $\sigma(\log(|\mathfrak{b}|+|\mathfrak{a}|),\Phi)=v_{\Phi}(\mathfrak{b})$. Lemma \ref{l:tian} shows that $T_{\log(|\mathfrak{b}|+|\mathfrak{a}|),\Phi}(-t)>1-t\lambda$ for $0<t\ll1$. Since $|\mathfrak{a}|^2\le Ce^{2t\lambda\Phi}(|\mathfrak{a}|^2+|\mathfrak{b}|^2)^{1-t}$, we obtain
	\[
	\frac{|\mathfrak{a}|^2}{|\mathfrak{a}|^2+|\mathfrak{b}|^2}|\mathfrak{q}|^2e^{-2\Phi}
	\le C|\mathfrak{q}|^2(|\mathfrak{a}|^2+|\mathfrak{b}|^2)^{-t}e^{-2(1-t\lambda)\Phi}\in L^1_o .
	\]
	 Conversely, the integrability means $\mathfrak{q}\mathfrak{a}\subseteq\mathcal{J}(\Phi+\log|\mathfrak{a}+\mathfrak{b}|)_o$. By  inequality~\eqref{eq:mult} and additivity of Zhou numbers, we have
	 \[1+v_{\Phi}(\mathfrak{a}+\mathfrak{b})=\sigma(\Phi+\log|\mathfrak{a}+\mathfrak{b}|,\Phi)<A_X(v_{\Phi})+v_{\Phi}(\mathfrak{q}\mathfrak{a})=1+v_{\Phi}(\mathfrak{a}),\]
	 which shows $v_{\Phi}(\mathfrak{a})>v_{\Phi}(\mathfrak{b})$.

	 	\emph{The algebraic criterion. }
	 Suppose that $v\in\operatorname{ZVal}_X(\mathfrak{q})$. Set
	 \[
	 \mathfrak c_m:=\mathfrak{a}^v_m(\mathfrak{a}+\mathfrak{b})^m,
	 \qquad m\geq1.
	 \]
	 Then $\mathfrak c_\bullet$ is a graded sequence of ideals.
	 By Theorem~\ref{thm:bgz}, we have
	 $\operatorname{lct}_X^{\mathfrak{q}}(\mathfrak{a}^v_\bullet)=1$.
	 Hence, for any $w\in\operatorname{Val}_X^*$,
	 \[
	 A_X(w)+w(\mathfrak{q}\mathfrak{a})\geq w(\mathfrak{a}^v_\bullet)+w(\mathfrak{a})\geq w(\mathfrak{a}^v_\bullet)+w(\mathfrak{a}+\mathfrak{b})=w(\mathfrak c_\bullet).
	 \]
	 Thus, $\operatorname{lct}_X^{\mathfrak{q}\mathfrak{a}}(\mathfrak c_\bullet)\in[1,+\infty)$ by equality~\eqref{eq:lct}. Theorem~\ref{thm:bgz} shows that  the first
	 inequality becomes equality if and only if $w=cv$ for some $c>0$.
	 The second inequality becomes equality if and only if
	 $w(\mathfrak{a})\leq w(\mathfrak{b})$. Thus, $v(\mathfrak{a})\leq v(\mathfrak{b})\Rightarrow$ $v$ computes $\operatorname{lct}_X^{\mathfrak{q}\mathfrak{a}}(\mathfrak c_\bullet)=1$.
	 Since $\operatorname{lct}_X^{\mathfrak{q}\mathfrak{a}}(\mathfrak c_\bullet)$ is finite
	 and there exists a valuation $w$ computing $\operatorname{lct}_X^{\mathfrak{q}\mathfrak{a}}(\mathfrak c_\bullet)$ (see Theorem~\ref{thm:bgz} or \cite[Theorem~7.3]{JM12}), it follows
	 that
	 \[
	 \operatorname{lct}_X^{\mathfrak{q}\mathfrak{a}}(\mathfrak c_\bullet)=1
	 \quad\Longleftrightarrow\quad
	 v(\mathfrak{a})\leq v(\mathfrak{b}).
	 \]
	 Therefore,
	 \[
	 \begin{aligned}
	 	v(\mathfrak{a})>v(\mathfrak{b})
	 	&\Longleftrightarrow
	 	\operatorname{lct}_X^{\mathfrak{q}\mathfrak{a}}(\mathfrak c_\bullet)>1\\
	 	&\Longleftrightarrow
	 	m\,\operatorname{lct}_X^{\mathfrak{q}\mathfrak{a}}(\mathfrak c_m)>1
	 	\quad\text{for some }m\geq1\\
	 	&\Longleftrightarrow
	 	\mathfrak{q}\mathfrak{a}\subseteq
	 	\mathcal{J}_X\big((\mathfrak{a}^v_m)^{1/m}(\mathfrak{a}+\mathfrak{b})\big)
	 	\quad\text{for some }m\geq1.
	 \end{aligned}
	 \]
	 
	 Now  assume that \eqref{eq:test} holds for any
	 nonzero ideals $\mathfrak{a},\mathfrak{b}$.
	 Let $w\geq v$ satisfy $A_X(w)+w(\mathfrak{q})\leq1$.
	 If $v(\mathfrak{a})>v(\mathfrak{b})$, then it follows from \eqref{eq:test} and $w(\mathfrak{a}^v_\bullet)\geq1$ that
	 \[
	 1<\operatorname{lct}_X^{\mathfrak{q}\mathfrak{a}}(\mathfrak c_\bullet)
	 \leq\frac{A_X(w)+w(\mathfrak{q}\mathfrak{a})}{w(\mathfrak c_\bullet)}
	 \leq\frac{1+w(\mathfrak{a})}{1+w(\mathfrak{a}+\mathfrak{b})}.
	 \]
	 Hence $w(\mathfrak{a})>w(\mathfrak{b})$.
	 Assume $w(\mathfrak{b})\ge v(\mathfrak{b})>0$. Then for any positive integers
	 $i,j$, 
	 \[	\frac{v(\mathfrak{a})}{v(\mathfrak{b})}>\frac ji
	 \Longrightarrow
	 \frac{w(\mathfrak{a})}{w(\mathfrak{b})}>\frac ji,\qquad
	 \frac{v(\mathfrak{a})}{v(\mathfrak{b})}<\frac ji
	 \Longrightarrow
	 \frac{w(\mathfrak{a})}{w(\mathfrak{b})}<\frac ji.	\]
	 It follows that $\frac{v(\mathfrak{a})}{v(\mathfrak{b})}
	 =\frac{w(\mathfrak{a})}{w(\mathfrak{b})}.$ Hence $w=cv$ for some $c\ge1$. By $c=A_X(w)+w(\mathfrak{q})\le1$, we have $w=v$. Then Lemma~\ref{l:zhou-max} gives $v\in\operatorname{ZVal}_X(\mathfrak{q})$.
\end{proof}

\section{Construction and analytic realization of Zhou valuations}\label{sec:normalization}
In this section, we prove $(3)\Rightarrow (2)$ of Theorem~\ref{thm:main} and reduce  $(1)\Rightarrow (3)$  to the quasi-monomiality of Zhou valuations on $\mathcal O_{\mathbb C^n,o}$.
\subsection{A sufficient condition for Zhou valuations}
We prove that quasi-monomial valuations are Zhou valuations up to rescaling.

\begin{proposition}\label{p:qm}\label{p:anchor}
	Let $v\in\operatorname{Val}_X^*$ satisfy one of the following conditions.
	\begin{enumerate}[label=\textup{(\roman*)}]
		\item $v$ is quasi-monomial.
		\item $X=\operatorname{Spec} k[z_1,\ldots,z_n]$ over a field $k$ of characteristic zero, $c_X(v)=o$, $k_v=k$, and $v$ computes  $\operatorname{lct}_X^{\mathfrak{q}}(\mathfrak{a}_\bullet)\in(0,+\infty)$.
	\end{enumerate}
	Then there is a nonzero ideal $\mathfrak{b}$ on $X$ such that
	\begin{equation}\nonumber 
		\frac{v}{A_X(v)+v(\mathfrak{b})}\in\operatorname{ZVal}_X(\mathfrak{b}).
	\end{equation}
If $X$ is affine, $\mathfrak{b}$ may be chosen as a principal ideal. In \textup{(ii)}, we can take $\mathfrak{b}=(g_0b_1\cdots b_r)\subseteq\mathfrak{q}$, where $g_0\in\mathfrak{q}$ satisfies $v(g_0)=v(\mathfrak{q})$ and $b_1,\ldots,b_r$ are polynomials whose values form a basis of $\operatorname{span}_{\mathbb{Q}}\Gamma_v$.
\end{proposition}

\begin{proof}
There exist an ideal $\mathfrak{q}$ and a graded sequence $\mathfrak{a}_\bullet$ such that $v$ computes $0<\operatorname{lct}_X^{\mathfrak{q}}(\mathfrak{a}_\bullet)<\infty$ (see \cite[Proposition~2.5]{JM14} for case \textup{(i)}). Denote that $\mathfrak{b}:=\mathfrak{q}\mathfrak c$ for a nonzero ideal $\mathfrak c$. For any valuation $w\ge v$, Proposition~\ref{p:comparison}
 shows that
	\[
	A_X(w)+w(\mathfrak{b})\ge A_X(v)+v(\mathfrak{q})+w(\mathfrak c)\ge A_X(v)+v(\mathfrak{b}).
	\]
	Assume the above inequality becomes equality, then   $w(\mathfrak c)=v(\mathfrak c)$ and $A_X(w)\le A_X(v)$, since $w(\mathfrak{q})\ge v(\mathfrak{q})$. Thus, by Lemma \ref{l:zhou-max}, it suffices to prove $w=v$ in this case. Note that $w$ and $v$ are equal on every factor of $\mathfrak c$.
	
	\emph{Case \textup{(i)}.} By  definition,
	there exists a log-smooth pair $\pi:(Y,D)\to X$
	such that $r_{Y,D}(v)=v$.
	Let $D_1,\ldots,D_s$ be the irreducible components
	of $D$ containing $c_Y(v)$.
	
	Choose affine neighborhoods $U=\operatorname{Spec} R$ of $c_X(v)$
	and $V=\operatorname{Spec} S\subseteq\pi^{-1}(U)$ of $c_Y(v)$.
	Shrinking $V$ if necessary, we may assume that
	$D_1,\ldots,D_s$ are the only components of $D$
	meeting $V$, with local equations $y_1,\ldots,y_s$
	respectively, and that
$V\cap D_1\cap\cdots\cap D_s$
	is irreducible with generic point $c_Y(v)$.
	
	Since $\pi$ is birational and of finite type,
	we can write
	\[
	S=R[a_1/f_1,\ldots,a_\ell/f_\ell]\subseteq\operatorname{Frac} R,
	\]
	where $a_j,f_j\in R$ and $f_j\ne0$.
	Following the idea in the proof of
	\cite[Proposition~2.5]{JM14}, we take
	$f=\prod_{j=1}^{\ell}f_j$ as a common denominator.
	Then $f(a_j/f_j)\in R$ for every $j$.
	
	Let $\mathfrak e$ be the ideal defining
	$X\setminus U$. Set
	\[
	\mathfrak f=\mathcal{O}_X\cap f\mathcal{O}_X,\qquad
	\mathfrak c=\mathfrak e\mathfrak f.
	\]
	In the equality case, we have
	\[
	w(\mathfrak e)=v(\mathfrak e)=0,\qquad
	w(\mathfrak f)=v(\mathfrak f).
	\]
	Thus $c_X(w)\in U$ and $w(f)=v(f)$.
	
	For any $0\ne a\in R$, the coherent ideal
	$\mathcal{O}_X\cap a\mathcal{O}_X$ restricts to $(a)$ on $U$.
	Since both centers belong to $U$, the assumption
	$w\ge v$ on $X$ implies that $w(a)\ge v(a)$.
	It follows that, for any $0\ne h\in S$, 
	\[
		w(h)=w(f^m h)-m w(f)
		\ge v(f^m h)-m v(f)
		=v(h)\ge0,
	\]
where $f^m h\in R$ for some positive integer $m$.
	Thus, $c_Y(w)\in V$ and $w(y_i)\ge v(y_i)>0$.
	
	Since $r_{Y,D}(v)=v$, Lemma~\ref{l:ret} gives
	\[
	\begin{aligned}
		A_X(v)
		&\ge A_X(w)
		\ge A_X(r_{Y,D}(w))
		=\sum_{i=1}^s A_X(\operatorname{ord}_{D_i})w(y_i)\\
		&\ge\sum_{i=1}^s A_X(\operatorname{ord}_{D_i})v(y_i)
		=A_X(v).
	\end{aligned}
	\]
	Hence, $A_X(w)=A_X(r_{Y,D}(w))$, $w(y_i)=v(y_i)$, and $w=r_{Y,D}(w)$.
	Thus $w$ is monomial on $(Y,D)$ and its center
	is the generic point of the irreducible intersection
	$V\cap D_1\cap\cdots\cap D_s$.
	Then $c_Y(w)=c_Y(v)$.
	Since $v$ and $w$ have the same center and
	the same monomial weights, we conclude that $w=v$.
	
\emph{Case \textup{(ii)}.} Take $\mathfrak c=(b_1\cdots b_r)$. Then $w(b_i)=v(b_i)$ for any $i$. As $v(b_1),\ldots,v(b_r)$ form a basis of $\operatorname{span}_{\mathbb{Q}}\Gamma_v$, for any $0\ne p\in k[z_1,\ldots,z_n]$, there exist a positive integer $N$ and $\alpha,\beta\in\mathbb{Z}_{\ge0}^r$ such that $Nv(p)+v(b^{\alpha})=v(b^\beta)$. Since $k_v=k$, there exists $a\in k^\times$ such that
	\[
	w(p^{N}b^{\alpha}-ab^\beta)\ge v(p^{N}b^{\alpha}-ab^\beta)>v(b^\beta)=w(b^\beta).
	\]
	Hence $w(p^{N}b^{\alpha})=w(b^\beta)$, which implies $w(p)=v(p)$. Then we have $w=v$.
\end{proof}

\subsection{Reduction to Zhou valuations on $\mathbb{C}^n$}\label{sec:principal}\label{sec:base}
In this section, we will show that, based on the previous discussion, we only need to discuss the Zhou valuations on $\mathbb{C}^n$.

Let $k$ be a field of characteristic zero. Let $z:=(z_1,\ldots,z_n)$, and $X:=\operatorname{Spec} k[z]$.
Let $v\in\operatorname{Val}_X^*$ be centered at the origin $o$ with $k_v=k$.  Denote the polynomials of degree at most $j$ by $P_j(k)$.

\begin{lemma}\label{l:base}
Let $0\ne g\in k[z]$ and $v\in\operatorname{ZVal}_X((g))$.
Given a finite subset $E\subseteq k$, there exists
a countable subfield $k_0\subseteq k$ containing $E$
and the coefficients of $g$ with the following property.

For any embedding $k_0\hookrightarrow\mathbb{C}$, write
$\widetilde f$ for the image of $f\in k_0(z)$ in $\operatorname{Frac}\mathcal{O}_o$.
Then there exists $\nu\in\operatorname{ZVal}_{\mathcal{O}_o}((\widetilde g))$
centered at $o$ such that
\[
\nu(\widetilde f)=v(f)\quad(f\in k_0(z)^\times),
\qquad k_\nu=\mathbb{C},
\]
and
\[
\nu(P_j(\mathbb{C})\setminus\{0\})
=v(P_j(k)\setminus\{0\})\quad(j\ge0).
\]
In particular, $\Gamma_\nu=\Gamma_v$.
\end{lemma}

\begin{proof}
	Fix $j\ge0$ and set $S_j:=v(P_j(k)\setminus\{0\})$. For any $\lambda\in S_j$, choose $f_\lambda\in P_j(k)$ satisfying $v(f_\lambda)=\lambda$. It is clear that
	\[
	v\Bigl(\sum_{\lambda\in F}c_\lambda f_\lambda\Bigr)
	=\min_{\lambda\in F}v(c_\lambda f_\lambda)=\min F, 
	\]
	where $F\subseteq S_j$ is a nonempty finite subset  and $c_\lambda\in k^\times$. Thus $\{f_\lambda:\lambda\in S_j\}$ is linearly independent and $\#S_j\le\dim_k P_j(k)$.
	If $\operatorname{span}_k\{f_\lambda:\lambda\in S_j\}\ne P_j(k)$, we can choose $p\in P_j(k)\setminus \operatorname{span}_k\{f_\lambda:\lambda\in S_j\}$ such that $v(p)=\max v(P_j(k)\setminus \operatorname{span}_k\{f_\lambda:\lambda\in S_j\})$ since $S_j$ is finite. As $k_v=k$, there is $c\in k$ such that $v(p-cf_{v(p)})=v(p)+v(p/f_{v(p)}-c)>v(p)$, hence
	\[p-cf_{v(p)}\in \operatorname{span}_k\{f_\lambda:\lambda\in S_j\},\]
which contradicts to $p\not\in \operatorname{span}_k\{f_\lambda:\lambda\in S_j\}$. 
Thus, $\{f_\lambda:\lambda\in S_j\}$ is a basis of $P_j(k)$ (cf.~\cite[Proposition~2.6]{KK}).

	Let $k_0$ be a field generated over $\mathbb{Q}$ by $E$ and the coefficients of $g$ and the elements of $\bigcup_j\{f_\lambda:\lambda\in S_j\}$. Embed $k_0$ in $\mathbb{C}$ and view $k_0[z]$ as a common subring of $k[z]$ and $\mathcal{O}_o$.
	For each $m\ge1$, set
	\[
	\mathfrak{a}_m:=\{f\in k_0[z]:v(f)\ge m\},\qquad
	\mathfrak{b}_m:=\widetilde{\mathfrak{a}_m}\mathcal{O}_o.
	\]
	For any $f\in \mathfrak{a}^v_m\cap P_j(k)$ ($\mathfrak{a}^v_m:=\{f\in k[z]:v(f)\ge m\}$), $f=\sum_{\lambda\in S_j}c_{\lambda}f_\lambda$ since $\operatorname{span}_k\{f_\lambda:\lambda\in S_j\}= P_j(k)$. As $\{f_\lambda:\lambda\in S_j\}\subseteq k_0[z_1,\ldots,z_n]$, we have $c_{\lambda}=0$ for any $\lambda<m$. Hence
	\[
	\mathfrak{a}_mk[z]=\mathfrak{a}^v_m:=\{f\in k[z]:v(f)\ge m\}.
	\]
	
	Let $Y:=\operatorname{Spec}\mathcal{O}_o$.  
	Since $\mathfrak{a}_m$ is $(z)$-primary, 
	$\mathfrak{a}_m^v=\mathfrak{a}_mk[z]$ and $\mathfrak{b}_m=\widetilde{\mathfrak{a}_m}\mathcal{O}_o$, the orders and log
	discrepancies of the divisors over the origin
	appearing in the computation of the jumping
	number are preserved under base change. Thus
	\[
	\operatorname{lct}_X^{(g)}(\mathfrak{a}_m^v)
	=\operatorname{lct}_{\operatorname{Spec} k_0[z]}^{(g)}(\mathfrak{a}_m)
	=\operatorname{lct}_Y^{(\widetilde g)}(\mathfrak{b}_m),
	\]
	which implies $\operatorname{lct}_Y^{(\widetilde g)}(\mathfrak{b}_\bullet)
	=\operatorname{lct}_X^{(g)}(\mathfrak{a}^v_\bullet)=1$ (since $v\in\operatorname{ZVal}_X((g))$).
	By Theorem~\ref{thm:bgz}, there exists
	$\nu\in\operatorname{ZVal}_Y((\widetilde g))$ computing
	$\operatorname{lct}_Y^{(\widetilde g)}(\mathfrak{b}_\bullet)$. Hence
	\[
	\nu(\mathfrak{b}_\bullet)=A_Y(\nu)+\nu(\widetilde g)=1.
	\]
	Hence $\nu(\mathfrak{b}_m)\geq m$ for every $m\geq1$.
Denote that $\mathfrak c_m
	:=\{f\in k_0[z]:\nu(\widetilde f)\geq m\}.$
	Then $\mathfrak{a}_m\subseteq\mathfrak c_m$.
	Applying the same discussion as above, we obtain that
	\[1=\operatorname{lct}_X^{(g)}(\mathfrak{a}_\bullet^v)\leq\operatorname{lct}_X^{(g)}(\mathfrak c_\bullet k[z])=\operatorname{lct}_Y^{(\widetilde g)}
		(\widetilde{\mathfrak c}_\bullet\mathcal{O}_o)\leq\operatorname{lct}_Y^{(\widetilde g)}(\mathfrak{a}_\bullet^\nu)=1.\]
	By Theorem~\ref{thm:bgz}, there exists
	$w\in\operatorname{ZVal}_X((g))$ computing
	$\operatorname{lct}_X^{(g)}(\mathfrak c_\bullet k[z])$.
	Thus
	\[
	\mathfrak{a}_m^v\subseteq\mathfrak c_m k[z]
	\subseteq\mathfrak{a}_m^w
	\qquad(m\geq1).
	\]
	Then we have $w\geq v$. By the definition of a Zhou valuation, we have
	$w=v$, which implies that $\mathfrak{a}_m=\mathfrak c_m$ for any $m\geq1$.
	Hence
	\begin{equation}\label{eq:base-change}
\nu(\widetilde f)=v(f)
\qquad(f\in k_0(z)^\times).
	\end{equation}
	Note that $\#S_j=\dim_k P_j(k)=\dim_{\mathbb{C}} P_j(\mathbb{C})$. Following from the discussion of the first paragraph and \eqref{eq:base-change}, 
	$\{\widetilde f_\lambda:\lambda\in S_j\}$
	forms a basis of $P_j(\mathbb{C})$ with distinct
	$\nu$-values and 
	\[
	\nu(P_j(\mathbb{C})\setminus\{0\})=S_j=v(P_j(k)\setminus\{0\})
	\qquad(j\geq0).
	\]
	
	For any $0\ne f\in\mathcal{O}_o$, let $f_j$ denote
	its Taylor polynomial of degree at most $j$.
	Since
	\[
	\nu(f-f_j)\geq(j+1)\nu(\mathfrak{m}),
	\]
	we have $\nu(f)=\nu(f_j)$ for all sufficiently
	large $j$. It follows that $\Gamma_\nu=\Gamma_v$.
	
Finally, we show that $k_\nu=\mathbb{C}$.
Let $f,h\in\mathcal{O}_o\setminus\{0\}$ satisfy
$\nu(f)=\nu(h)=\lambda_0$.
Choose $j$ sufficiently large such that
\[
\nu(f-f_j)>\lambda_0,\qquad
\nu(h-h_j)>\lambda_0.
\]
Since $\{\widetilde f_\lambda:\lambda\in S_j\}$ is a basis
of $P_j(\mathbb{C})$ and $\nu(\widetilde f_\lambda)=\lambda$,
we have
\[
f_j=a\widetilde f_{\lambda_0}
+\sum_{\lambda>\lambda_0}a_\lambda\widetilde f_\lambda,\qquad
h_j=b\widetilde f_{\lambda_0}
+\sum_{\lambda>\lambda_0}b_\lambda\widetilde f_\lambda,
\]
where $a,b\in\mathbb{C}^\times$. It follows that
\[
\nu\left(f-\frac{a}{b}h\right)>\lambda_0,
\]
which shows $k_\nu=\mathbb{C}$.
Thus, Lemma \ref{l:base} holds.
\end{proof}

As a consequence of the above discussion, we obtain the
following reduction of the main theorem (Theorem~\ref{thm:main}) and its
analytic formulation.

\begin{corollary}\label{c:analytic-reduction}
	The following statements are equivalent.
	\begin{enumerate}
		\item[\normalfont (A)]Theorem~\ref{thm:main} holds.
		
		\item[\normalfont (B)] For every dimension $n\geq1$ and every
		nonzero ideal $\mathfrak{q}\subseteq\mathcal{O}_o$, any  Zhou valuation $\nu$
		related to $\mathfrak{q}$ satisfying $k_\nu=\mathbb{C}$ and $c_{\operatorname{Spec}\mathcal{O}_o}(\nu)=o$ is quasi-monomial.
		
		\item[\normalfont (C)] For every dimension $n\geq1$ and every Zhou weight
		$\Phi$ related to $|\mathfrak{q}|^2$, there exist
		a proper modification $\pi:Y\to U$ of a neighborhood
		$U$ of $o$, a simple normal crossings divisor
		$D=\sum_i D_i$ on $Y$, an irreducible component
		$Z$ of $D_1\cap\cdots\cap D_r$ with $\pi(Z)=\{o\}$,
		and $\alpha=(\alpha_1,\ldots,\alpha_r)\in\mathbb{R}_{>0}^r$
		such that the Zhou number
		\begin{equation}\label{eq:zhou-kiselman}
			\sigma(u,\Phi)=\nu_{Z,\alpha}(u\circ\pi)
			\qquad\text{for every }u\in\operatorname{PSH}_o,
		\end{equation}
		where $\nu_{Z,\alpha}$ denotes the generic Kiselman
		number along $Z$ with respect to $D_1,\ldots,D_r$
		and weights $\alpha_1,\ldots,\alpha_r$.
	\end{enumerate}
\end{corollary}

\begin{proof}
	 \textup{(A)}$\Rightarrow$\textup{(B)} is clear.
  Now, we assume that \textup{(B)} holds. For Theorem~\ref{thm:main}, \textup{(2)}$\Rightarrow$\textup{(1)}  and \textup{(3)}$\Rightarrow$\textup{(2)} follow from Theorem \ref{thm:bgz} and Proposition~\ref{p:qm}, respectively. By Remark~\ref{r:local},
	Theorem~\ref{thm:reduce} and
	Proposition~\ref{p:qm}\,\textup{(ii)}, to prove Theorem~\ref{thm:main},  it suffices to
	prove that every Zhou valuation $v$ on $k[z]$ centered
	at $o$ with $k_v=k$ is quasi-monomial.
	By Lemma~\ref{l:base}, there exists 
	$\nu\in\operatorname{ZVal}_{\mathcal{O}_o}((\widetilde g))$ centered at $o$ such that
	\[
	\operatorname{rat.rk}(\nu)=\operatorname{rat.rk}(v),\qquad k_\nu=\mathbb{C}.
	\]
	It follows from \textup{(B)} that $\nu$ is quasi-monomial.
	Since $k_\nu=\mathbb{C}$, Abhyankar's equality
	(see Lemma~\ref{l:abhy}) shows $\operatorname{rat.rk}(v)=\operatorname{rat.rk}(\nu)=n$ and $v$ is quasi-monomial.
	Thus, \textup{(B)} implies \textup{(A)}.

	We now prove the equivalence of \textup{(B)} and
	\textup{(C)}. Assume that \textup{(B)} holds. Let $\Phi$ be a  Zhou weight related
	to $|\mathfrak{q}|^2$ and put $v=v_\Phi$. Since \textup{(B)} is equivalent to 
	\textup{(A)}, we can
	assume that $v$ is quasi-monomial. Choose a modification
	$\pi:Y\to U$ and $(Z,\alpha)$ as in
	\cite[\S3.3]{JM14} such that
	\[
	v(f)=\nu_{Z,\alpha}(\log|f\circ\pi|)
	\qquad(0\ne f\in\mathcal{O}_o).
	\]
	This means that if $u$ has analytic singularities, then $\sigma(u,\Phi)$ is just the Kiselman number $\nu_{Z,\alpha}(u\circ\pi)$.
	For any general plurisubharmonic function $u$ near $o$, put $\mathfrak{I}_m=\mathcal{J}(mu)_o$.
	By \eqref{eq:mult} and Demailly's approximation
	$u\leq m^{-1}\log|\mathfrak{I}_m|+O(1)$, we have
	\[
	m\sigma(u,\Phi)-A_X(v)
	< v(\mathfrak{I}_m)\leq m\sigma(u,\Phi),
	\qquad X=\operatorname{Spec}\mathcal{O}_o.
	\]
	It follows from \cite[Proposition~3.12(iii)]{JM14} that
	\[
	\sigma(u,\Phi)
	=\lim_{m\to\infty}\frac{v(\mathfrak{I}_m)}{m}
	=\nu_{Z,\alpha}(u\circ\pi).
	\]
	This gives \textup{(B)}$\Rightarrow$\textup{(C)}.
	
	Conversely, we assume that \textup{(C)} holds. For any Zhou valuation $v$ satisfying the conditions in \textup{(B)},  there exists a  Zhou weight $\Phi$ related to $|\mathfrak{q}|^2$ such that $v=v_\Phi$.
	As \textup{(C)} holds, 
	just take $u=\log|f|$ and  we have
	\[
	v(f)=v_\Phi(f)=\sigma(\log|f|,\Phi)=\nu_{Z,\alpha}(\log|f\circ\pi|)
	\qquad(0\ne f\in\mathcal{O}_o),
	\]
	which implies that $v$ is quasi-monomial. 
	Thus, we have \textup{(C)}$\Rightarrow$\textup{(B)}.
\end{proof}

\section{A division property of Zhou valuations}
\label{sec:division}
In this section, we prove a division property
of Zhou valuations.

Follow the notations in Section~\ref{sec:base}.
Let $v\in\operatorname{ZVal}_X((g))$ be centered at $o$ satisfying
$k_v=k$, where $0\ne g\in k[z]$.

\begin{proposition}\label{p:division}
	Let  $h\in k(z)^\times$. If $v(h^e)=v(F)$ $(0\ne F\in k[z])$ for some positive integer $e$, then there exists $G\in k[z]$
	such that
	\begin{equation}\nonumber
	v(gh)=v(G)<v(G-gh).
	\end{equation}
\end{proposition}

For $f\in\mathcal{O}_v$, let $\overline{f}$ denote its residue class in $k_v$. Since $k_v=k$, $\overline{h^e/F}\in k^\times$. Without loss of generality, we can assume  $v(h^e/F-1)>0$. If $h^e=F$, then $h\in k[z]$, and we take $G=gh$. Otherwise, denote that
\begin{equation}\label{eq:pq}
	S:=h^e/F-1=P/Q,\qquad P,Q\in k[z]\setminus\{0\},\qquad v(P)>v(Q).
\end{equation}

\subsection{Proof of Proposition~\ref{p:division}}\label{sec:analytic}
By Lemma~\ref{l:base}, choose a countable subfield
$k_0\subseteq k$ such that $g,F,P,Q\in k_0[z]$
and $h\in k_0(z)$, and fix an embedding
$k_0\hookrightarrow\mathbb{C}$.
For $f\in k_0(z)$, denote by $\widetilde f$ its image
under the induced embedding
\[
k_0(z)\hookrightarrow\mathbb{C}(z)\hookrightarrow\operatorname{Frac}\mathcal{O}_o.
\]
Then there exists $\nu\in\operatorname{ZVal}_{\mathcal{O}_o}((\widetilde g))$
centered at $o$ such that
\[
\nu(\widetilde f)=v(f),\qquad f\in k_0(z)^\times.
\]
 $\Phi$ is the Zhou weight related to
$|\widetilde g|^2$ such that
$\nu(f)=\sigma(\log|f|,\Phi)$ for any $f\in\mathcal{O}_o\setminus\{0\}.$
We omit the tildes in the following for simplicity.

Let $\chi:=\Phi+\frac1e\log|F|.$ From \eqref{eq:pq}, we have
 $(Qh)^e=FQ^{e-1}(P+Q)$ and 
 \begin{equation}\label{eq:qh}
|Qh|^2\le 2^{1/e}|F|^{2/e}(|P|^2+|Q|^2).
 \end{equation}
Thus, $Qh$ is locally bounded and holomorphic. Since $\nu(P)>\nu(Q)$, it follows from Proposition~\ref{p:test} that
\[
\frac{|gPQh|^2}{(|P|^2+|Q|^2)^2}e^{-2\chi}
\le 2^{1/e}\frac{|gP|^2}{|P|^2+|Q|^2}e^{-2\Phi}\in L^1_o .
\]
By the strong openness property  (\cite{GZ}), $\frac{|gPQh|^2}{(|P|^2+|Q|^2)^{(2+\delta)}}e^{-2\chi}
\in L^1_o$ for some $\delta>0.$ Using Skoda's division theorem \cite[Th\'eor\`eme~1]{Sk} with generators $P,Q$, we obtain that
\begin{equation}\label{eq:div}
gPQh=PU+QV,\qquad U,V\in\mathcal{J}(\chi+\log(|P|+|Q|))_o.
\end{equation}
Take $H:=V/P=(gQh-U)/Q$. Note that $|H|^2(|P|^2+|Q|^2)=|V|^2+|gQh-U|^2$. Then, it follows from \eqref{eq:qh} and \eqref{eq:div} that 
\[
|H|^2=\frac{|gQh-U|^2+|V|^2}{|P|^2+|Q|^2}\in L^1_o,
\]
which implies $H\in\mathcal{O}_o$.
Since $\sigma(\log(|P|+|Q|),\Phi)=\min\{\nu(P),\nu(Q)\}=\nu(Q)$, it follows from \eqref{eq:mult} that
\[
1+\nu(Qh)=1+\frac{\nu(F)}e+\nu(Q)
\le \sigma(\chi+\log(|P|+|Q|),\Phi)<1-\nu(g)+\nu(U).
\]
Hence $\nu(U)>\nu(gQh)$. As $U=Q(gh-H)$, we have
$\nu(gh-H)>\nu(gh)$.

For sufficiently large $j$, the Taylor polynomial $H_j$  of degree at most $j$ satisfies $\nu(H_j)=\nu(gh)=v(gh)$. Thus,  Lemma~\ref{l:base} tells us that there exists $G_0\in P_j(k)$ satisfying $v(G_0)=v(gh)$. Since $k_v=k$, we have $v(gh-G)>v(gh)=v(G)$, where  $G=cG_0$ and $c\in k$.

Thus, Proposition~\ref{p:division} holds.

\subsection{An another proof of Proposition~\ref{p:division}}\label{sec:Another}

Since $v(S)=v(P)-v(Q)>0$ and  $v\in\operatorname{ZVal}_X((g))$, Proposition~\ref{p:test} gives $m\ge1$ such that, for $\mathfrak{I}=\mathfrak{a}^v_m$,
\[gP\in\mathcal{J}_X\big(\mathfrak{I}^{1/m}(P,Q)\big).\]
Let $(P,Q)$ and $(F)$ be the ideals generated by $P,Q$ and $F$, respectively.
Note that $\mathfrak{I},(P,Q),(F)$ are all ideals in $k[z]$ and we also view  $\mathfrak{I},(P,Q),(F)$ as coherent ideal sheaves on $X=\mathbb{A}_k^n$. 
Let $\pi:Y\to X$ be a common log resolution of $\mathfrak{I},(P,Q),(F)$ (see \cite[Theorem~26]{Kol}). Denote by $E,B,F'$ the effective divisors on $Y$ such that
\[
\mathfrak{I}\mathcal{O}_Y=\mathcal{O}_Y(-E),\qquad (P,Q) \mathcal{O}_Y=\mathcal{O}_Y(-B),\qquad
F'=\operatorname{div}_Y(F).
\]

Denote $U=Y \backslash \{S\circ \pi=\infty\}$ and  $V=Y \backslash \{S\circ \pi=0\}$. One has $Y=U\cup V$ and $c_Y(v)\in U$ since $v(Q/P)<0$. We also note that  $S=\frac{P}{Q}$ is regular and $\operatorname{div}(Q)|_U=B$ on $U$ and $\frac{1}{S}=\frac{Q}{P}$ is regular and $\operatorname{div}(P)|_V=B$ on $V$.

Let $D$ be a $\mathbb{Q}$-divisor on $Y$ and recall that $\mathcal L_D:=\mathcal{O}_Y(K_{Y/X}-\lfloor D\rfloor)$ (for the definition of $\mathcal L_D$, see Lemma \ref{l:multiplier}).
By the construction of $\pi$, we know $gP\in\mathcal{J}_X\big(\mathfrak{I}^{1/m}(P,Q)\big)$ is equivalent to $(gP)\circ \pi\in \mathcal{O}_Y(K_{Y/X}-\lfloor E/m+B\rfloor)$.
It follows from Lemma \ref{l:multiplier} ($s\sim (gP)\circ \pi, L\sim E/m+B, U\sim Y$) that for any 
$w\in \operatorname{Val}_{X}^{*}=\operatorname{Val}_{Y}^{*}$, one has
\begin{equation}
	\label{eq:valuation1}
	A_X(w)+w(gP)>w(E/m+B)=w(E/m)+w(B).
\end{equation}
Now restricting \eqref{eq:valuation1} to $w\in \operatorname{Val}_{Y}^{*}$ with $c_Y(w)\in V$ and using $\operatorname{div}(P)|_V=B$ on $V$, we obtain
\begin{equation}
	\label{eq:valuation2}
	A_X(w)+w(g)>w(E/m).
\end{equation}
By Lemma \ref{l:multiplier} ($s\sim g\circ \pi, L\sim E/m, U\sim V$) again, we have $g\in \mathcal L_{E/m}(V)$.

On $U$, the equality $h^e=F(1+P/Q)$ and the regularity of $P/Q$ imply that   
\begin{equation}
	\label{eq:valuation3}
	w(h)\ge w(F')/e
\end{equation}
for any valuation $w\in \operatorname{Val}_{Y}^{*}$ with $c_Y(w)\in U$. 
Since $A_X(w)>0$ and $w(g)\geq0$, we have
$
A_X(w)+w(gh)>w(\frac{F'}{e}),
$
for any valuation $w\in \operatorname{Val}_{Y}^{*}$ with $c_Y(w)\in U$. 
Hence Lemma~\ref{l:multiplier} shows
$
gh\in\mathcal L_{F'/e}(U).
$

It follows from inequalities \eqref{eq:valuation2}, \eqref{eq:valuation3} and Lemma \ref{l:multiplier} ($s\sim (gh)\circ \pi, L\sim E/m+F'/e, U\sim U\cap V$) that $$gh\in \mathcal L_{E/m+F'/e}(U\cap V).$$
Set $\Delta=E/m+F'/e$ and $D_1=K_{Y/X}$. Then one has 
$$
\mathcal{J}(Y,\Delta)=\mathcal{O}_Y(-\lfloor\Delta\rfloor),\qquad
\mathcal{O}_Y(D_1)\otimes\mathcal{J}(Y,\Delta)=\mathcal L_{E/m+F'/e}.
$$
Since $X=\mathbb A_k^n$, we have $K_X\sim 0$.
Moreover, $F'$ is principal. Hence
\[
D_1-(K_Y+\Delta)
=-\pi^*K_X-\frac{E}{m}-\frac{F'}{e}
\sim_{\mathbb Q}-\frac{E}{m}.
\]
It follows from $\mathcal{O}_Y(-E)=\mathfrak{I}\mathcal{O}_Y$  and $E$ is an effective Cartier divisor on $Y$ that $-E$ is $\pi$-nef (see \cite[Section 3]{Dem}).
Thus $D_1-(K_Y+\Delta)\sim_{\mathbb Q}-\frac{E}{m}$ is also $\pi$-nef. 
Since $\pi$ is birational, its generic fiber is a point.
As every line bundle on a point is big, every
$\mathbb{Q}$-divisor on $Y$ is $\pi$-big by definition.

Next, we would like to apply the relative version of Nadel's vanishing theorem (see \cite[Theorem~3.4.2]{Fuj}) to the morphism $\pi:Y\to X$ and the $\mathbb{Q}$-divisor $\Delta=E/m+F'/e$. Although the original statement of the relative Nadel's vanishing theorem is over $\mathbb{C}$, by the Lefschetz principle (see \cite[\S2]{Fuj23}), we can extend it to the case  when $k$ is any algebraically closed field of characteristic zero. 
Thus, it follows from the relative version of Nadel's vanishing theorem over $k$ that
for any $i>0$, we have
\begin{equation}
	\label{eq:vanishing}
	H^0\bigl(X,R^i\pi_*(\mathcal O_Y(D_1)
	\otimes\mathcal{J}(Y,\Delta))\bigr)
	= H^0\bigl(X,R^i\pi_*\mathcal L_{E/m+F'/e}\bigr)
	= 0.
\end{equation}
Since $X$ is affine, we have the following standard isomorphism \cite[Chapter~III, Proposition~8.5]{Hartshorne}
\begin{equation}\nonumber
	\begin{aligned}
		H^1\bigl(Y,\mathcal L_{E/m+F'/e}\bigr)
		\cong H^0\bigl(X,R^1\pi_*\mathcal L_{E/m+F'/e}\bigr)
		= 0,
	\end{aligned}
\end{equation}
where the last equality follows from \eqref{eq:vanishing}.

Set $\mathcal F:=\mathcal L_{E/m+F'/e}$.
The Mayer-Vietoris sequence
\cite[Chapter~II, 5.10]{Ive86}
for the open cover $Y=U\cup V$ gives the following
long exact sequence
\[
\begin{aligned}
	0\rightarrow H^0(Y,\mathcal F)
	&\rightarrow H^0(U,\mathcal F)
	\oplus H^0(V,\mathcal F)
	\xrightarrow{\ \rho\ } H^0(U\cap V,\mathcal F)
	\rightarrow H^1(Y,\mathcal F)
	\rightarrow\cdots,
\end{aligned}
\]
where
$
\rho(s_U,s_V)
=s_U|_{U\cap V}-s_V|_{U\cap V}.
$
Since $H^1(Y,\mathcal F)=0$, the map $\rho$ is surjective.
As $gh\in\mathcal F(U\cap V)$, there exist sections
\[
s_U\in\mathcal L_{E/m+F'/e}(U),\qquad
s_V\in\mathcal L_{E/m+F'/e}(V)
\]
such that $gh=s_U-s_V$ on $U\cap V$.

Recall that $
\mathcal L_{E/m+F'/e}=\mathcal{O}_Y(K_{Y/X}-\lfloor E/m+F'/e\rfloor)$
and $
\mathcal L_{F'/e}=\mathcal{O}_Y(K_{Y/X}-\lfloor F'/e\rfloor)$. Since $E$ is effective, we have $\mathcal L_{E/m+F'/e}\subseteq\mathcal L_{F'/e}$.
It follows from  $gh\in\mathcal L_{F'/e}(U)$
and $\mathcal L_{E/m+F'/e}\subseteq\mathcal L_{F'/e}$ that
we know $gh-s_U$ on $U$ and $-s_V$ on $V$ can glue together and give a section
\[
G\in\mathcal L_{F'/e}(Y)=H^0\bigl(X,\mathcal{J}_X((F)^{1/e})\bigr)\subseteq k[z].
\]
On $U$ we have $gh-G=s_U\in\mathcal L_{E/m+F'/e}(U)$.
It follows  from $\mathfrak{I}=\mathfrak{a}^v_m$, $A_X(v)+v(g)=1$, $c_Y(v)\in U$ and
Lemma~\ref{l:multiplier}
($s\sim (gh-G)\circ\pi, L\sim E/m+F'/e, U\sim U, w\sim v$)
that 
\[
\begin{aligned}
	A_X(v)+v(gh-G)
	&>v(E/m+F'/e)\\
	&=v(\mathfrak{I})/m+v(F)/e\\
	&\geq 1+v(h)\\
	&=A_X(v)+v(gh).
\end{aligned}
\]
This proves that $v(G-gh)>v(gh)$ and we know
$
v(G)=\min\{v(gh),v(G-gh)\}=v(gh).
$

This completes the proof.

\section{Proof of the main theorem}\label{sec:count}

In this section, we prove Theorem~\ref{thm:main}.
Follow the notations in Section~\ref{sec:base}.
Let $v\in\operatorname{ZVal}_X((g))$ be centered at $o$ satisfying
$k_v=k$, where $0\ne g\in k[z]$. 

Let $\Gamma:=v(k(z)^\times)$. Let us consider the graded semigroup of values (see \cite[\S\S3.9--3.10]{Ok})
\[
S_j:=v(P_j(k)\setminus\{0\}),\qquad
\Sigma:=\{(j,\gamma):j\in\mathbb{Z}_{\ge0},\ \gamma\in S_j\}.
\]
Since $(1,0)\in\Sigma$ and every nonzero rational function is a
quotient of polynomials, $\Sigma$ generates $\mathbb{Z}\times\Gamma$.
 By the proof of Lemma~\ref{l:base},
\begin{equation}\label{eq:basis}
	\#S_j=\dim_k P_j(k)=\binom{j+n}{n}.
\end{equation}
The degree $j$ slice of the saturation of $\Sigma$
in $\mathbb{Z}\times\Gamma$ (see \cite[Definition~2.11]{Kato})
 is defined as
\[
S_j^{\rm sat}
:=\{\gamma\in\Gamma:e\gamma\in S_{ej}
\text{ for some integer }e\ge1\}.
\]
It is clear that $S_i^{\rm sat}\subseteq S_j^{\rm sat}$ for $(i\le j)$ and
$S_i^{\rm sat}+S_j^{\rm sat}\subseteq S_{i+j}^{\rm sat}.$

\begin{lemma}\label{l:finite}
	For any integer $N\ge0$ satisfying	$(N+1)v(\mathfrak{m})>v(g)+jA_X(v),$
	we have
	\begin{equation}\nonumber
		v(g)+S_j^{\rm sat}\subseteq S_N,\qquad
		\#S_j^{\rm sat}\le\binom{N+n}{n}.
	\end{equation}
\end{lemma}

\begin{proof}
For $\gamma=v(h)\in S_j^{\rm sat}$ ($h\in k(z)$), there exist a positive integer $e\in\mathbb{Z}_{>0}$ and $F\in P_{ej}(k)$ such that $v(h^e)=v(F).$
By Proposition~\ref{p:division} and the Izumi estimate
\cite[Proposition~5.10]{JM12}, there exists $G\in k[z]$ such that
\[
v(G)=v(gh)
=v(g)+\frac{v(F)}e
\le v(g)+A_X(v)\frac{\operatorname{ord}_o F}{e}
\le v(g)+jA_X(v).
\]	Let $G_N$ be the Taylor polynomial of $G$
	of degree at most $N$. Since
	\[
	v(G-G_N)
	\ge (N+1)v(\mathfrak{m})>v(G),
	\]
	we have $v(gh)=v(G)=v(G_N)\in S_N$.
	Hence, it follows from \eqref{eq:basis} that
	\[
	v(g)+S_j^{\rm sat}\subseteq S_N,\qquad
	\#S_j^{\rm sat}\le\#S_N=\binom{N+n}{n}.
	\]
\end{proof}

Choose $b_1,\ldots,b_r\in k[z]\setminus\{0\}$ ($r=\operatorname{rat.rk}(v)$) such that $v(b_1),\ldots,v(b_r)$ 
form a $\mathbb{Q}$-basis of $\operatorname{span}_{\mathbb{Q}}\Gamma$. We identify $\Gamma$
with a subgroup of $\mathbb{Q}^r$ such that
\[
v(b_i)=\mathbf e_i,\qquad
\mathbb{Z}^r\subseteq\Gamma\subseteq\mathbb{Q}^r,
\]
where $\mathbf e_1,\ldots,\mathbf e_r$ are the standard basis
vectors of $\mathbb{Q}^r$. Denote that 
$L=1+\sum_{i=1}^r\deg b_i.$

\begin{proof}[\normalfont\bfseries Proof of Theorem~\ref{thm:main}]
	It suffices to prove that $v$ is quasi-monomial (see Corollary~\ref{c:analytic-reduction}).

	We claim that for any $j\ge1$ and $v(f)=\gamma\in S_j$ ($0\ne f\in P_j(k)$),
\begin{equation}\label{eq:box}
	(\gamma/j+[0,1)^r)\cap\Gamma\subseteq S_L^{\rm sat}\qquad\#((\gamma/j+[0,1)^r)\cap\Gamma)<+\infty.
\end{equation}
	Indeed, 
	for $\gamma/j+u$ on the left, choose a positive
	multiple $e$ of $j$ such that $eu\in\mathbb{Z}^r$.
	Then
	\[
	v(f^{e/j}\prod_{i=1}^r b_i^{eu_i})=e(\gamma/j+u),\qquad
	\deg( f^{e/j}\prod_{i=1}^r b_i^{eu_i})\le e+\sum_{i=1}^r eu_i\deg b_i\le eL,
	\]
	which implies $\gamma/j+u\in S_L^{\rm sat}$. Thus \eqref{eq:box} holds by Lemma~\ref{l:finite}.
	
	Taking $\gamma=0$ in \eqref{eq:box}, we obtain
	$\#(\Gamma\cap [0,1)^r)<\infty$.
	Since $\mathbb{Z}^r\subseteq\Gamma$, we have  $\#(\Gamma\cap [0,j)^r)=j^r\cdot\#(\Gamma\cap [0,1)^r)$.

	For any $\gamma\in S_j$, taking the ceiling
	coordinatewise (see \cite[\S3, proof of Proposition~1]{Kho}),
	we obtain from \eqref{eq:box} that
	\[
	\lceil\gamma/j\rceil
	\in(\gamma/j+[0,1)^r)\cap\mathbb{Z}^r
	\subseteq S_L^{\rm sat},
	\]
which implies $j\lceil\gamma/j\rceil-\gamma\in\Gamma\cap[0,j)^r.$
	The map
	\[
	\begin{aligned}
		S_j&\longrightarrow
		S_L^{\rm sat}\times(\Gamma\cap[0,j)^r),\\
		\gamma&\longmapsto
		(\lceil\gamma/j\rceil,j\lceil\gamma/j\rceil-\gamma)
	\end{aligned}
	\]
	is injective. Consequently, by \eqref{eq:basis},
	\[
	\binom{j+n}{n}
	=\#S_j
	\le\#S_L^{\rm sat}\cdot\#(\Gamma\cap[0,j)^r)
	\le C j^r.
	\]
	Letting $j\to+\infty$, we have $n\le r$.
	It follows from
	Lemma~\ref{l:abhy}  that $v$ is quasi-monomial.
\end{proof}

\vspace{.1in} {\em Acknowledgements}. 
The authors would like to thank Mattias Jonsson, Lin Zhou for helpful discussions. The second-named and sixth authors were supported by National Key R\&D Program of China 2021YFA1003100.  The second-named  author was also supported by NSFC-12425101. The third-named author was supported by NSFC-12401099 and the Talent Fund of Beijing Jiaotong University 2024-004. The fifth-named author was supported by NSFC-12501106.

\vspace{.1in} {\em AI Declaration}.
During the preparation of this work, the author used AI as an auxiliary tool. The author takes full responsibility for all content of this paper.

\end{document}